\documentclass[11pt,letterpaper,preprint]{imsart}
\usepackage[margin=1in]{geometry}
\usepackage{amsmath,amssymb,amsthm,mathtools,mathrsfs}
\usepackage[numbers]{natbib}
\newcommand{\Ind}{\mathbf{1}}
\makeatletter
\patchcmd{\@ssect}{\phantomsection\addcontentsline}{\addcontentsline}{}{}
\makeatother
\usepackage[colorlinks=true,allcolors=blue]{hyperref}
\startlocaldefs
\setpkgattr{title}{skip}{0pt}
\newcommand{\msversion}{189}
\newcommand{\law}{\mathcal L}
\newcommand{\dd}{\,d}
\newcommand{\msdate}{December 30, 2026}
\numberwithin{equation}{section}
\theoremstyle{plain}
\newtheorem{theorem}{Theorem}[section]
\newtheorem{proposition}[theorem]{Proposition}
\newtheorem{lemma}[theorem]{Lemma}
\newtheorem{corollary}[theorem]{Corollary}
\theoremstyle{definition}

\newtheoremstyle{boldremark}
  {\medskipamount}{\medskipamount}{\normalfont}{}{\bfseries}{.}{.5em}{}
\theoremstyle{boldremark}

\newcommand{\E}{\mathbf{E}}
\newcommand{\Pp}{\mathbf{P}}
\newcommand{\R}{\mathbb{R}}
\newcommand{\tr}{\operatorname{tr}}

\newcommand{\Cov}{\operatorname{Cov}}
\allowdisplaybreaks[2]
\newcommand{\KL}{D_{\mathrm{KL}}}
\newcommand{\arx}[1]{\mbox{\href{https://arxiv.org/abs/#1}{arXiv:#1}}}

\newcommand{\Kpsi}{K_{\psi_2}}
\newcommand{\cx}{\preceq_{\mathrm{cx}}}

\endlocaldefs
\hypersetup{bookmarksdepth=3,pdftitle={Integrated minimum mean-square error and entropic optimal transport},pdfauthor={Mayya Zhilova},pdfsubject={Version \msversion, \msdate}}
\begin{document}
\pagestyle{plain}
\setlength{\footskip}{26pt}
\setlength{\emergencystretch}{2em}
\begin{frontmatter}
\pdfsubject{Version \msversion, \msdate}

\pdftitle{Integrated minimum mean-square error and entropic optimal transport\thanksref{A1}}
\thankstext{A1}{First appeared on arXiv on Dec. 30, 2026.}

\pdfkeywords{Integrated MMSE, Gaussian channel, mutual information, entropic optimal transport, information-constrained optimal transport, Gaussian width, sub-Gaussian comparison, convex ordering, rate-distortion theory, 60E15, 49Q22, 62B10, 94A17, 94A34}
\title{Integrated minimum mean-square error and entropic optimal transport}
\runtitle{Integrated MMSE and entropic optimal transport}

\begin{aug}
\author{\fnms{Mayya} \snm{Zhilova}\thanksref{a2}}
\runauthor{M. Zhilova}
\thankstext[\ensuremath{\ast\ast}]{a2}{Support by the National Science Foundation Award CAREER DMS-2048028 is gratefully acknowledged.} 
\address{School of Mathematics\\ Georgia Institute of Technology\\
Atlanta, GA 30332-0160 USA\\
 e-mail: \href{mailto:mzhilova@math.gatech.edu}{\texttt{mzhilova@math.gatech.edu}}}
\end{aug}

\begin{abstract}
For a square-integrable random vector $X$, let $M(X)$ denote the minimum
mean-square error (MMSE) in estimating $X$ from $uX+Z$, integrated over $u>0$,
where $Z$ is independent standard Gaussian noise. Let $G(X)$ be
the maximal Gaussian correlation of $X$, defined as the supremum of
the expected inner product over all couplings of $X$ with a standard
Gaussian vector. We prove
\[
 G(X)\le M(X)\le\frac{\pi}{2}G(X).
\]
Both constants are optimal in every dimension. The upper bound resolves
a conjecture of Khribch and Ch\'erief-Abdellatif \cite{kca}, while the lower bound
extends their one-dimensional result to arbitrary dimensions. Equality holds on the
left exactly for constant $X$ and on the right exactly for Gaussian
$X$, including singular laws. We prove these inequalities by establishing
sharp two-sided bounds for entropic optimal transport with a Gaussian
marginal in terms of a weighted integral of mutual information in the
Gaussian channel and letting the regularization parameter tend to zero.

We derive an exact deficit formula for the lower entropic bound and
characterize weak limits under vanishing deficits without uniform
second-moment assumptions. For the maximal Gaussian correlation under
a mutual information constraint, we obtain bounds with optimal
dimension-free constants and characterize equality in two refined
inequalities.
Applications include a comparison of integrated estimation risks,
a sharp dimension-free inequality for Gaussian width, and improved
comparison constants for sub-Gaussian vectors and processes.
\end{abstract}
\end{frontmatter}
\thispagestyle{plain}

\section{Introduction}

We consider a Gaussian channel with
square-integrable random input $X\in\R^d$ and output
\begin{equation}\label{eq:channel}
 Y_u=uX+Z,\qquad u\ge0,
\end{equation}
where $u$ is the amplitude parameter and the Gaussian noise
$Z\sim\gamma_d=\mathcal N(0,I_d)$ is independent of $X$, with $I_d$
the $d\times d$ identity matrix. We write $\law(Y)$ for the law of a
random vector $Y$, and $\|\cdot\|$ for the Euclidean norm.
The minimum mean-square error (MMSE) in estimating $X$ from the noisy
observation $Y_u$ is
\begin{equation}\label{eq:mmse}
 m_X(u)=\inf_f\E\|X-f(Y_u)\|^2
       =\E\|X-\E[X\mid Y_u]\|^2 ,
\end{equation}
where $f$ ranges over Borel maps from $\R^d$ to $\R^d$.
The conditional mean estimator has a different law from $X$ whenever
$m_X(u)>0$, since its second moment is strictly smaller than that of $X$.

Khribch and Ch\'erief-Abdellatif~\cite[Section~5]{kca} studied the
quadratic optimal transport map $T_u$ from $\law(Y_u)$
to $\law(X)$. It minimizes $\E\|Y_u-T(Y_u)\|^2$ over Borel maps
$T\colon\R^d\to\R^d$ for which $T(Y_u)$ has the law of $X$. Since $Y_u$ has a density, the results of Brenier and McCann~\cite{brenier,mccann}
ensure that $T_u$ exists and is unique $\law(Y_u)$-almost everywhere.

We compare the mean-square error of $T_u(Y_u)$ with that of the
conditional mean estimator.
At any fixed $u>0$, the risk $\E\|X-T_u(Y_u)\|^2$ of the transport
estimator can exceed $m_X(u)$ by an arbitrarily large factor as the
dimension and the signal law vary~\cite[Proposition~6]{kca}.
This raises the question of whether a universal comparison becomes
possible after integration over the amplitude parameter $u$.

The integrated MMSE $M(X)$, studied by Zadik~\cite[Lemma~2.5]{zadik}
and by Khribch and Ch\'erief-Abdellatif~\cite[Proposition~1]{kca}, and
the maximal Gaussian correlation $G(X)$~\cite[(5)]{kca} are~defined~by
\begin{equation}\label{eq:MB}
 M(X)=\int_0^\infty m_X(u)\dd u,\qquad
 G(X)=\sup_{Z\sim\gamma_d}\E X^\top Z ,
\end{equation}
where the supremum is over all joint laws of $(X,Z)$ with marginals
$\law(X)$ and $\gamma_d$.
$G(X)$ is a special case of Fernique's functional (see \cite{fern76} and
\cite[Sections~0.1--0.3]{fern81}),
with Gaussian process $(t^\top Z)_{t\in\R^d}$ and probability measure $\law(X)$.
Khribch and Ch\'erief-Abdellatif~\cite[Theorem~3, (38)--(39)]{kca}
proved that in every dimension
\begin{equation}\label{eq:transport-risk}
 \int_0^\infty \E\|X-T_u(Y_u)\|^2\dd u=2G(X).
\end{equation}
Consequently, comparing the two integrated risks reduces to finding sharp
universal bounds on $M(X)$ in terms of $G(X)$.

For $c>0$, \eqref{eq:mmse} gives $m_{cX}(u)=c^2m_X(cu)$, so integration
over $u$ yields $M(cX)=cM(X)$. The same scaling holds for $G$ by
\eqref{eq:MB}. For Gaussian inputs in
model~\eqref{eq:channel}, Khribch and Ch\'erief-Abdellatif~\cite[Example~1]{kca}
observed the identity $M(X)=(\pi/2)G(X)$ (see \eqref{eq:gaussian-mmse}),
which motivated their conjecture that $\pi/2$ is the best possible
constant in the inequality $M(X)\le C G(X)$~\cite[Conjecture~1]{kca}.

We prove this conjecture and answer the question posed in
\cite[Section~7]{kca} by extending their one-dimensional lower
bound~\cite[Lemma~5]{kca} to arbitrary dimensions. For every
square-integrable random vector $X$ in $\R^d$, Theorem~\ref{thm:area} states that
\[
 G(X)\le M(X)\le\frac{\pi}{2}G(X).
\]
Both constants are optimal in every dimension, even among finitely
supported laws. By \eqref{eq:transport-risk}, the ratio $2G(X)/M(X)$ of the
integrated risks of the transport and conditional mean estimators lies
in $[4/\pi,2)$ for every nonconstant $X$ (see \eqref{eq:risk-ratio}).

The maximization problem defining $G(X)$ in \eqref{eq:MB} is equivalent
to a quadratic optimal transport problem with marginals $\law(X)$ and
$\gamma_d$. For $a>0$, subtracting the mutual information penalty
$I(X;Z)/a$ from the expected inner product in \eqref{eq:MB} yields
the normalized entropic optimal transport value
$\mathcal F_a(X)/a$ (see \eqref{eq:entropic-value}). In
Theorem~\ref{thm:entropic}, we bound this value above and below by
constant multiples of a weighted integral of $I(X;Y_u)$ over $0<u\le 2a$,
with weights determined by the Marchenko--Pastur law. Both constants
are optimal for every $a>0$ in every dimension. As $a\to\infty$, the two
entropic bounds imply \eqref{eq:main}, with the lower bound giving the
conjectured upper bound on $M(X)$. Proposition~\ref{prop:interpolation}
provides an exact formula for the deficit in the lower entropic bound.
The proof of the upper entropic bound in Section~\ref{sec:reverse}
also yields a dimension-dependent refinement of $G(X)\le M(X)$.

Theorem~\ref{thm:limits} characterizes weak limits of sequences of
square-integrable random vectors $X_n$ approaching equality in \eqref{eq:main}. The limit is a point
mass if the deficit in the lower bound tends to zero and Gaussian if
the deficit in the upper bound tends to zero.
For the normalized entropic deficits in \eqref{eq:finite-deficits},
the roles of the lower and upper bounds are reversed for sequences
of parameters $a_n>0$ satisfying $\limsup_{n\to\infty}a_n>0$.
No uniform bound on second moments is required.

We improve the constant in the sub-Gaussian comparison theorem for
convex functions (Corollary~\ref{cor:cx}). For processes
with sub-Gaussian increments, we reduce the comparison coefficient
from $2e$ to $\pi e/2$ (see the \hyperlink{result.process.3}{subsequent remark}). In Corollary~\ref{cor:width} we determine
the optimal dimension-free constants relating the Gaussian width of a
finite set $T$ to the maximum of $M(X)$ over laws supported on $T$.
In each fixed dimension, both constants can be improved.

In Section~\ref{sec:rate} we impose the constraint $I(X;Z)\le R$
on the couplings in \eqref{eq:MB}. Theorem~\ref{thm:budget} gives
lower and upper bounds for the resulting maximal Gaussian correlation
in terms of weighted integrals of $\min\{2R,I(X;Y_u)\}$ and
$\min\{R,I(X;Y_u)\}$, respectively. For each finite $R>0$, the
dimension-free constants are optimal, and both inequalities are strict
for nonconstant $X$. Proposition~\ref{prop:refined-budget} refines
both bounds. At every such $R$, equality in the refined lower bound
characterizes Gaussian laws, including singular ones, and equality in
the refined upper bound characterizes Gaussian laws with covariance
$\sigma^2 I_d$, $\sigma\ge0$. The latter is also the equality class
for the dimension-dependent upper bound on $G(X)$ in
Section~\ref{sec:reverse}. These comparisons yield bounds on the
MMSE integrated over a finite interval. We also determine the best
constant in the upper bound of a related rate-distortion inequality
(Corollary~\ref{cor:rd}).

\subsection{Related work}\label{sec:related}

\paragraph{Mutual information and MMSE.}
The I--MMSE identity of Guo, Shamai and Verd\'u~\cite[Theorem~2]{gsv}
states that in a vector Gaussian channel the derivative of mutual
information with respect to the signal-to-noise ratio equals half the
MMSE. In model~\eqref{eq:channel},
this parameter is $u^2$, so
\begin{equation}\label{eq:immse-differential}
 \frac{d}{du}I(X;Y_u)=u\,m_X(u),\qquad
 \int_0^\infty m_X(v)\dd v=\int_0^\infty I(X;X+rZ)\dd r .
\end{equation}
The second identity in \eqref{eq:immse-differential} follows from the first
by Tonelli's theorem and the change of variables $r=1/v$~\cite[Proposition~2]{kca}.

\paragraph{Gaussian width and integrated estimation risks.}
For a nonempty finite set $T\subset\R^d$, the Gaussian width satisfies
\begin{equation}\label{eq:width-id}
 w(T):=\E\max_{t\in T}t^\top Z=\max_{X:\,X\in T\ \mathrm{a.s.}}G(X),
\end{equation}
since one may choose $X$ to maximize $t^\top Z$ over $t\in T$.
Zadik~\cite[Proposition~2.3, (8) and Lemmas~2.4--2.6]{zadik}
identified $2w(T)$ as the integrated risk of maximum
likelihood estimation over $T$. He studied the supremum of $M(X)$ over
laws on $T$ and bounded $M(X)$ below by a rate-distortion integral.

For integrated MMSE, Khribch and Ch\'erief-Abdellatif~\cite[Theorem~1]{kca}
obtained $G(X)/\sqrt2\le M(X)\le 2G(X)$ in every dimension. They also bounded the supremum of $M(X)$ over laws supported
on a finite set $T$ between $w(T)/\sqrt2$ and $2w(T)$~\cite[Corollary~4]{kca}.

\paragraph{Entropic optimal transport and rate-distortion theory.}
Liu~\cite[(31)]{liusoft} considered entropic optimal transport with a
mutual information penalty. With one Gaussian marginal,
Liu~\cite{liulift,liurd} established two-sided bounds in terms of
rate-distortion integrals, with universal multiplicative constants.

\paragraph{Sub-Gaussian comparison in the convex ordering.}
The Gaussian comparison for positively homogeneous convex functions of
centered sub-Gaussian vectors follows from Talagrand's process comparison
theorem~\cite[Theorem~15]{tal87}. Under a sub-Gaussian tail bound on
one-dimensional projections, van Handel~\cite[Theorem~1.1]{vh} established
the comparison for all convex functions by a duality argument based on
Liu~\cite[Corollary~2]{liulift}. Using the normalization \eqref{eq:sg}
with $\sigma=1$, Song and Talagrand~\cite{st} gave a short proof of the general
result. The problem is to find the smallest constant $c\ge0$ such that
\[
 \E f(X)\le\E f(cZ),\qquad Z\sim\gamma_d,
\]
for every such $X$ and every convex function $f\colon\R^d\to\R$.
Khribch and Ch\'erief-Abdellatif~\cite[(9)]{kca} obtained the constant
$2\sqrt2$ and observed that their conjecture would improve it to
$\pi/\sqrt2$~\cite[Section~7]{kca}.

Under this normalization, the optimal constant
is at least $\tfrac89\sqrt{\pi\log 2}$ for $d=2$~\cite[Remark~3]{zhang}
and $1.328$ for $d\ge4$~\cite[Corollary~3]{kca}. In dimension one,
Davis and Power~\cite{dp} determined the optimal constant under a
sub-Gaussian tail bound, and Zhang~\cite{zhang} under a bound on the
moment generating function.

\section*{Notation}

\paragraph{Random vectors and matrices.}
We write $Y\sim P$ if $Y$ has law $P$.
We write $\Rightarrow$ for weak convergence of laws. The $L^2$-norm of a
square-integrable random vector $Y$ is $\|Y\|_{L^2}=(\E\|Y\|^2)^{1/2}$,
and $\Ind_A$ denotes the indicator of an event $A$. For real symmetric matrices $A,B$ of
the same size, $A\succeq B$ (respectively $A\succ B$) means that $A-B$
is positive semidefinite (respectively positive definite).
For a $d\times d$ matrix $\Sigma\succeq0$, let $\sqrt\Sigma$ denote
the positive semidefinite square root of $\Sigma$.
The symbols $\tr$ and $\Cov$ denote the matrix trace and covariance, respectively.
Throughout, Gaussian laws may have singular covariance, including zero
covariance. In Gaussian observation models such as
\eqref{eq:channel} and $X+rZ$, the Gaussian noise is independent of the
input. In optimization problems over couplings, we allow arbitrary
couplings with the specified Gaussian marginal, subject to any stated
constraints.

\paragraph{Asymptotic notation.}
For positive quantities $A$ and $B$ depending on a parameter,
we write $A\sim B$ if $A/B\to1$ in the specified limit.
For nonnegative quantities $A,B$, we write $A\asymp B$ if
$cB\le A\le CB$ for some absolute constants $0<c\le C<\infty$,
independent of all parameters.

\paragraph{Quadratic Wasserstein distance.}
For probability measures $P,Q$ on $\R^d$ with finite second moments,
the quadratic Wasserstein distance $W_2(P,Q)$ is given by
\[
 W_2^2(P,Q)=\inf_{U\sim P,\,V\sim Q}\E\|U-V\|^2,
\]
where the infimum is over all couplings of $P$ and $Q$.
Tightness and lower semicontinuity ensure that the infimum is attained.

\paragraph{Entropy and mutual information.}
For probability measures $P,Q$ on the same measurable space, the relative
entropy (Kullback--Leibler divergence) is
$\KL(P\Vert Q)=\int\log(dP/dQ)\dd P$ if $P\ll Q$,
and $+\infty$ otherwise.
We use natural logarithms. For a law $P$ on $\R^d$ with density $p$,
we write $h(P)=-\int_{\R^d}p(x)\log p(x)\dd x$ for its differential
entropy whenever the integral is defined, with $0\log 0=0$.
For $Y\sim P$, we also write $h(Y)=h(P)$.

For random vectors $Y,V$, the mutual information is
$I(Y;V)=\KL(\law(Y,V)\Vert\law(Y)\otimes\law(V))\in[0,\infty]$.
We write $\law(U\mid\nobreak W)$ for a regular conditional law of $U$ given $W$.
The conditional mutual information is
\[
 I(U;V\mid W)=\E\KL\!\left(
 \law(U,V\mid W)\,\middle\Vert\,\law(U\mid W)\otimes\law(V\mid W)
 \right).
\]
For $Y\in\R^d$ and $Z\sim\gamma_d$ independent of $Y$, we use the notation
\[
 I_Y(u):=I(Y;uY+Z),\qquad u\ge0.
\]

\paragraph{Sub-Gaussian parameters.}
For centered $X$, let $\sigma_X^2$ be the infimum of the variance proxies $\sigma^2\ge0$ satisfying
\begin{equation}\label{eq:sg}
 \E e^{t^\top X}\le \exp(\sigma^2\|t\|^2/2),\qquad t\in\R^d.
\end{equation}
We call $\sigma_X$ the sub-Gaussian parameter of $X$. We say that $X$ is
sub-Gaussian if $\sigma_X<\infty$.
For a real-valued random variable $\xi$ and a random vector $X\in\R^d$,
we use the Luxemburg normalization of the Orlicz norm associated with
$\psi_2(t)=e^{t^2}-1$ and define
\begin{equation}\label{eq:orlicz}
 \|\xi\|_{\psi_2}=\inf\{k>0:\E e^{\xi^2/k^2}\le2\},\qquad
 \Kpsi(X)=\sup_{\theta\in\R^d:\,\|\theta\|=1}\|\theta^\top X\|_{\psi_2}.
\end{equation}
We take $\inf\varnothing=+\infty$.

\section{Main results}\label{sec:results}

\subsection{Sharp bounds for the integrated MMSE}\label{sec:integrated}
For the Gaussian channel \eqref{eq:channel}, the choices $f(y)=0$ and
$f(y)=y/u$ in \eqref{eq:mmse} give
\begin{equation}\label{eq:mmse-bound}
 m_X(u)\le\min\{\E\|X\|^2,d/u^2\},\qquad u>0.
\end{equation}
Both functionals in \eqref{eq:MB} are finite and invariant under translations.

\begin{theorem}[Sharp integrated MMSE bounds]\label{thm:area}%
\pdfbookmark[3]{Theorem \ref*{thm:area} (Sharp integrated MMSE bounds)}{result.area}%
For every square-integrable random vector $X$,
\begin{equation}\label{eq:main}
 G(X)\le M(X)=\int_0^\infty I(X;X+rZ)\dd r\le\frac\pi2 G(X).
\end{equation}
Equality on the left holds exactly for constant $X$ and on the
right exactly for Gaussian $X$, possibly singular. Both constants
are optimal in each dimension, even for finitely supported laws.
\end{theorem}

By \eqref{eq:transport-risk} and Theorem~\ref{thm:area}, for nonconstant $X$,
the ratio of the integrated risks of the transport estimator and the
conditional mean estimator satisfies
\begin{equation}\label{eq:risk-ratio}
 \frac4\pi\le\frac{2G(X)}{M(X)}<2 .
\end{equation}
Equality on the left holds exactly for nonconstant Gaussian inputs. For the two-point example of Khribch and Ch\'erief-Abdellatif~\cite[Appendix~D, p.~36]{kca},
with masses $p$ and $1-p$, the ratio tends to $2$ as $p\downarrow0$.

Integrating the first identity in \eqref{eq:immse-differential}
and applying Tonelli's theorem, we obtain
\begin{equation}\label{eq:immse}
 I_X(u)=\int_0^u v m_X(v)\dd v,\qquad
 M(X)=\int_0^\infty \frac{I_X(v)}{v^2}\dd v.
\end{equation}
For a Gaussian random vector $X$ with covariance matrix $\Sigma$,
diagonalization gives (see \cite[Proposition~1(iii) and Example~1]{kca})
\begin{equation}\label{eq:gaussian-mmse}
 G(X)=\tr\sqrt\Sigma,\qquad m_X(u)=\tr\{\Sigma(I_d+u^2\Sigma)^{-1}\}.
\end{equation}
Hence $M(X)=(\pi/2)\tr\sqrt\Sigma$.

\subsection{Entropic optimal transport with a Gaussian marginal}\label{sec:finite}
Following Liu~\cite[(31)]{liusoft} and~\cite[(3)--(4)]{liurd},
we define the entropic optimal transport value for $a>0$ by
\begin{equation}\label{eq:entropic-value}
 \mathcal F_a(X)=\sup_{Z\sim\gamma_d}\{a\E X^\top Z-I(X;Z)\}.
\end{equation}
The supremum is over the same couplings as in \eqref{eq:MB}.
Thus $0\le\mathcal F_a(X)\le aG(X)$ by testing the independent coupling and using $I(X;Z)\ge0$.

The Marchenko--Pastur law $\nu$ with parameter $1$~\cite{mp} is supported on $[0,4]$ and has density
\begin{equation}\label{eq:mp-density}
 p_\nu(x)=\frac1{2\pi}\sqrt{\frac{4-x}{x}},\qquad 0<x<4.
\end{equation}
By \eqref{eq:mmse-bound} and \eqref{eq:immse},
$I_X(a\sqrt x)/x\le a^2\E\|X\|^2/2$ for $x>0$.
Its value at $x=0$ is immaterial in integrals against $\nu$,
since $\nu(\{0\})=0$.

\begin{theorem}[Sharp entropic optimal transport bounds]\label{thm:entropic}%
\pdfbookmark[3]{Theorem \ref*{thm:entropic} (Sharp entropic optimal transport bounds)}{result.entropic}%
For every square-integrable $X$ and every $a>0$,
\begin{equation}\label{eq:finite}
 U_a(X):=\int_0^4 \frac{I_X(a\sqrt x)}{x}\dd\nu(x)
 \le\mathcal F_a(X)\le\frac\pi2 U_a(X).
\end{equation}
Equality on the left holds exactly for Gaussian laws, possibly
singular, and on the right exactly for point masses. Both constants
are optimal for each $a>0$ in each dimension.
\end{theorem}

At any fixed $a>0$, requiring equality on the left in
\eqref{eq:finite} for every scalar
Gaussian input determines $\nu$ uniquely among probability measures
on $[0,4]$ (Lemma~\ref{lem:gaussian}).

Both functionals in \eqref{eq:finite} are translation invariant and satisfy
$\mathcal F_a(cX)=\mathcal F_{ac}(X)$ and $U_a(cX)=U_{ac}(X)$ for $c>0$,
by rescaling the input in \eqref{eq:entropic-value} and \eqref{eq:finite}.
Using the density \eqref{eq:mp-density}, \eqref{eq:immse} and the monotone convergence theorem gives
\begin{equation}\label{eq:limit}
 \widetilde U_a(X):=\frac{U_a(X)}a
 =\frac1\pi\int_0^{2a}\sqrt{4-u^2/a^2}\,I_X(u)\,\frac{du}{u^2}
 \uparrow \widetilde U_\infty(X):=\frac2\pi M(X),\quad a\to\infty.
\end{equation}
The scaling identity for $U_a$ implies $\widetilde U_a(cX)=c\widetilde U_{ac}(X)$ for $c>0$.
Given any coupling of $X$ and $Z\sim\gamma_d$, we introduce $Z'\sim\gamma_d$ independent of $(X,Z)$.
For $0<\rho<1$, the data-processing inequality implies (cf.~\cite[proof of Theorem~2.5]{bwo})
$I(X;\rho Z+\sqrt{1-\rho^2}\,Z')\le-(d/2)\log(1-\rho^2)$.
Taking the supremum over the couplings of $X$ and $Z$, we obtain
\[
 \rho G(X)+\frac{d}{2a}\log(1-\rho^2)\le\frac{\mathcal F_a(X)}a\le G(X).
\]
Since $\mathcal F_a(X)/a$ is nondecreasing in $a$, letting $a\to\infty$ and
then $\rho\uparrow1$ yields
\begin{equation}\label{eq:entropic-limit}
 \frac{\mathcal F_a(X)}a\uparrow G(X),\quad a\to\infty.
\end{equation}
The inequalities in \eqref{eq:main} follow by dividing \eqref{eq:finite}
by $a$ and applying \eqref{eq:limit} and \eqref{eq:entropic-limit}.

\subsection{Weak limits under vanishing deficits}\label{sec:weak-limits}

We extend the equality cases in Theorems~\ref{thm:area}
and~\ref{thm:entropic} to weak limits.
We call the nonnegative difference between the two sides of an inequality
its \emph{deficit}. For $a>0$, the normalized deficits for the lower and
upper bounds in \eqref{eq:finite} are, respectively,
\begin{equation}\label{eq:finite-deficits}
 \Delta_a^-(X):=\frac{\mathcal F_a(X)-U_a(X)}a,\qquad
 \Delta_a^+(X):=\frac{(\pi/2)U_a(X)-\mathcal F_a(X)}a.
\end{equation}
By \eqref{eq:limit} and \eqref{eq:entropic-limit}, we have
$\Delta_a^\pm(X)\to\Delta_\infty^\pm(X)$ as $a\to\infty$, where
\begin{equation}\label{eq:limiting-deficits}
 \Delta_\infty^-(X):=G(X)-\frac2\pi M(X),\qquad
 \Delta_\infty^+(X):=M(X)-G(X).
\end{equation}
Thus $\Delta_\infty^-(X)=(2/\pi)[(\pi/2)G(X)-M(X)]$ is the scaled deficit
of the upper bound in \eqref{eq:main}, whereas $\Delta_\infty^+(X)$ is
the deficit of its lower bound.

\begin{theorem}[Gaussian and point-mass weak limits]\label{thm:limits}%
\pdfbookmark[3]{Theorem \ref*{thm:limits} (Gaussian and point-mass weak limits)}{result.limits}%
Let $X_n$ be square-integrable random vectors in $\R^d$ with $X_n\Rightarrow X$
as $n\to\infty$. Then
\begin{align*}
 \Delta_\infty^-(X_n)&\to0 &&\Longrightarrow\quad X\text{ is Gaussian},\\
 \Delta_\infty^+(X_n)&\to0 &&\Longrightarrow\quad X\text{ is constant}.
\end{align*}
If $(a_n)_{n\ge1}$ is a sequence of positive parameters with
$\limsup_{n\to\infty}a_n>0$, then
\begin{align*}
 \Delta_{a_n}^-(X_n)&\to0 &&\Longrightarrow\quad X\text{ is Gaussian},\\
 \Delta_{a_n}^+(X_n)&\to0 &&\Longrightarrow\quad X\text{ is constant}.
\end{align*}
\end{theorem}

No uniform bound on the second moments of $X_n$ or moment assumption on
the limiting random vector $X$ is required. The condition
$\limsup_{n\to\infty}a_n>0$ cannot be omitted from the second part of
Theorem~\ref{thm:limits}.
Indeed, if $a_n\to0$, then $\Delta_{a_n}^\pm(X)\to0$ for every fixed
$X\in L^2$, by \eqref{eq:finite} and $U_a(X)\le a^2\E\|X\|^2/2$.

\subsection{Applications to convex ordering and Gaussian width}\label{sec:applications}

For integrable random vectors $Y,V\in\R^d$, we write $Y\cx V$ if
\begin{equation}\label{eq:convex-order}
 \E f(Y)\le\E f(V)
\end{equation}
for every convex function $f\colon\R^d\to\R$, allowing $+\infty$ for the
expectations. We say that $Y$ is dominated by $V$ in the convex ordering.

\begin{corollary}[Sub-Gaussian comparison in the convex ordering]\label{cor:cx}%
\pdfbookmark[3]{Corollary \ref*{cor:cx} (Sub-Gaussian comparison in the convex ordering)}{result.cx}%
Let $X$ be a centered sub-Gaussian random vector in $\R^d$ and
$Z\sim\gamma_d$. Then
\begin{equation}\label{eq:cx}
 X\cx\frac{\pi}{\sqrt2}\,\sigma_X Z,\qquad
 X\cx\pi\sqrt{\frac{\log 2}{2}}\,\Kpsi(X)Z .
\end{equation}
\end{corollary}

We do not claim optimality of the constants in \eqref{eq:cx}.

\paragraph{Remark on processes with sub-Gaussian increments.}%
\pdfbookmark[3]{Processes with sub-Gaussian increments}{result.process}%
Suppose that $(X_t)_{t\in T}$ is a centered integrable process on a
nonempty finite set $T\subset\R^d$ and
\[
 \E e^{\lambda(X_t-X_s)}\le e^{\lambda^2\|t-s\|^2/2},
 \qquad s,t\in T,\quad\lambda\in\R.
\]
For any random index $Y\in T$ on the same probability space, the
first inequality below is due to Khribch and Ch\'erief-Abdellatif~\cite[Theorem~4, (46)]{kca}.
The second follows from Theorem~\ref{thm:area} and improves their
coefficient $2e$ to $\pi e/2$.
\[
 \E X_Y\le e M(Y)\le\frac{\pi e}{2}G(Y).
\]
For real constants $(b_t)_{t\in T}$, we choose $Y$ as the first maximizer
of $X_t+b_t$ in a fixed order on $T$. By the definition of $G(Y)$
in \eqref{eq:MB},
\[
 \E\max_{t\in T}(X_t+b_t)
 \le\frac{\pi e}{2}G(Y)+\E b_Y
 \le\E\max_{t\in T}\left(\frac{\pi e}{2}t^\top Z+b_t\right),
 \qquad Z\sim\gamma_d.
\]

\begin{corollary}[Integrated MMSE and Gaussian width]\label{cor:width}%
\pdfbookmark[3]{Corollary \ref*{cor:width} (Integrated MMSE and Gaussian width)}{result.width}%
For every finite set $T\subset\R^d$ containing at least two points, with
$w(T)$ defined in \eqref{eq:width-id}, we have
\[
 w(T)<M_T<\frac\pi2 w(T),\qquad
 M_T:=\max_{X:\,X\in T\ \mathrm{a.s.}}M(X).
\]
Both dimension-free constants are optimal. For each fixed $d\ge1$,
there exists $\varepsilon_d>0$ such that, uniformly over these sets,
\[
 1+\varepsilon_d\le\frac{M_T}{w(T)}\le\frac\pi2-\varepsilon_d.
\]
\end{corollary}

\section{Proofs of Theorems~\ref{thm:entropic} and~\ref{thm:limits}}\label{sec:entropic}

For the lower bound in \eqref{eq:finite}, we construct a monotone
interpolation from $U_a(X)/a$ to $\mathcal F_a(X)/a$. The score inequality
in Lemma~\ref{lem:score} ensures that the derivative of the interpolation
is nonnegative. Its proof combines the conditional Cram\'er--Rao and
Gaussian Poincar\'e inequalities with a divided-difference identity for
the Marchenko--Pastur law. Integrating the derivative gives the exact
formula \eqref{eq:deficit} for $\Delta_a^-(X)$. Together with the second
part of Lemma~\ref{lem:score}, this formula establishes the Gaussian
limit assertion in Theorem~\ref{thm:limits}.

For the upper bound, we study the variation of $G(X+rZ)$ with the
noise standard deviation $r$. We derive the estimate we need from
the Gaussian Talagrand inequality. It is also a consequence of the
conditional transport inequality of Bai, Wu and \"Ozg\"ur. The resulting estimate bounds $\Delta_a^+(X)$
from below by a nonnegative, weakly lower semicontinuous integral that
vanishes only for point masses. If this deficit tends to zero under
the hypotheses of Theorem~\ref{thm:limits}, the weak limit must therefore
be a point mass.

\subsection{An integrated score inequality for Gaussian convolutions}\label{sec:score}

For square-integrable $Y$ in $\R^d$, independent $Z\sim\gamma_d$, $u\ge0$ and $a>0$, we define
\begin{equation}\label{eq:residual}
 e_u(Y)=Y-\E[\E[Y\mid uY+Z]\mid Y],\qquad
 b_a(Y)=a\int_0^4 e_{a\sqrt x}(Y)\dd\nu(x).
\end{equation}
By the conditional form of Jensen's inequality and \eqref{eq:mmse},
$\|e_u(Y)\|_{L^2}^2\le m_Y(u)\le\E\|Y\|^2$.

\begin{lemma}[Integrated score inequality and Gaussian weak limits]\label{lem:score}%
\pdfbookmark[3]{Lemma \ref*{lem:score} (Integrated score inequality and Gaussian weak limits)}{result.score}%
For every square-integrable $Y$ in $\R^d$ and $a>0$,
\begin{equation}\label{eq:gap}
 H_a(Y):=\E\|b_a(Y)\|^2-a^2\int_0^4 x m_Y(a\sqrt x)\dd\nu(x)\ge0.
\end{equation}
Suppose $Y_n$ are square-integrable random vectors in $\R^d$ and
$(a_n)_{n\ge1}$ is a sequence of positive parameters with $\inf_{n\ge1}a_n>0$.
If $Y_n\Rightarrow Y$ and $H_{a_n}(Y_n)\to0$ as $n\to\infty$, then $Y$ is Gaussian.
We impose no moment assumptions on $Y$.
\end{lemma}

\begin{proof}[Proof of Lemma~\ref{lem:score}]%
\pdfbookmark[3]{Proof of Lemma \ref*{lem:score}}{proof.score}%
Let $N$ be standard Brownian motion in $\R^d$, independent of $Y$.
For $s>0$, let $q_s$ be the density of $Y^{(s)}=Y+N_s$.
The score, the Hessian of the log-density, the Fisher information
and the conditional expectation of the score given $Y$ are defined by
\begin{equation}\label{eq:score-notation}
 \begin{aligned}
 L_s&=\nabla\log q_s, & K_s&=\nabla^2\log q_s,\\
 J_s(Y)&=\E\|L_s(Y^{(s)})\|^2, & \bar L_s&=\E[L_s(Y^{(s)})\mid Y].
 \end{aligned}
\end{equation}
We write $J_s=J_s(Y)$ when the input is fixed.
Differentiating the Gaussian convolution, we find the first identity below
(cf.~\cite[(56)--(57)]{gsv}):
\begin{equation}\label{eq:score}
 L_s(Y^{(s)})=-\frac1s\E[N_s\mid Y^{(s)}],\qquad
 -s\bar L_s=e_{1/\sqrt s}(Y),\qquad
 d-sJ_s=s^{-1}m_Y(1/\sqrt s).
\end{equation}
Since $Y^{(s)}/\sqrt s$ has the form \eqref{eq:channel} with input $Y$,
amplitude parameter $u=1/\sqrt s$ and noise $N_s/\sqrt s$, and since
$Y=Y^{(s)}-N_s$, the last two identities follow from
\[
 \begin{aligned}
 e_{1/\sqrt s}(Y)
 &=\E[\E[N_s\mid Y^{(s)}]-N_s\mid Y]
 =-s\bar L_s,\\
 m_Y(1/\sqrt s)
 &=\E\|N_s-\E[N_s\mid Y^{(s)}]\|^2
 =sd-s^2J_s.
 \end{aligned}
\]
Differentiating once more, we obtain (cf.~\cite[(14)]{pp})
\[
 K_s(Y^{(s)})=s^{-2}\Cov(N_s\mid Y^{(s)})-s^{-1}I_d.
\]
The formulas for $L_s$ and $K_s$ hold for arbitrary input laws, as do
\eqref{eq:delta} and \eqref{eq:poincare} below. The conditional form of
Jensen's inequality gives moments of every order for $L_s(Y^{(s)})$ and
$K_s(Y^{(s)})$, uniformly over input laws and locally uniformly in $s>0$.

\paragraph{A two-time Fisher information inequality.}
For $0<s<t$ and $h=t-s$, we prove that
\begin{equation}\label{eq:delta}
 D_{s,t}(Y):=\frac{J_s-J_t}{h}
       -\E\tr\{K_s(Y^{(s)})K_t(Y^{(t)})\}\ge0,
\end{equation}
with equality only for Gaussian $Y$. Given $Y^{(t)}=y$, the conditional
density of $Y^{(s)}$ is
\[
 p_y(z)=\frac{q_s(z)}{(2\pi h)^{d/2}q_t(y)}
             \exp\left(-\frac{\|z-y\|^2}{2h}\right).
\]
For fixed $y$,
\[
 \frac{p_y(z)}{q_s(z)}\le\frac{(2\pi h)^{-d/2}}{q_t(y)}.
\]
The moment bounds under $q_s$ therefore imply that $L_s$ and $K_s$ have
finite moments of every order under $p_y$. Since $q_s$ is bounded, the
Gaussian factor ensures that $p_y$ itself has moments of every order.
The first two derivatives of $q_s$ are bounded and integrable by
differentiation of the Gaussian kernel. The product formula for $p_y$
therefore gives, for fixed $y$,
\[
 \nabla p_y,\quad \|z\|\nabla p_y,\quad \nabla^2p_y\in L^1(dz).
\]
Together with the preceding moment bounds, these estimates justify
integration by parts with a smooth compactly supported cutoff
$\chi(z/R)$ equal to one near the origin, followed by $R\to\infty$.
Differentiating $q_t$ and integrating by parts against $p_y$, we obtain
the conditional covariance and Fisher information matrices
\[
 \begin{aligned}
 \Sigma_y&=hI_d+h^2K_t(y),\\
 \mathcal J_y&=-\E[\nabla^2\log p_y(Y^{(s)})\mid Y^{(t)}=y]\\
 &=h^{-1}I_d-\E[K_s(Y^{(s)})\mid Y^{(t)}=y].
 \end{aligned}
\]
It follows from the formula for $K_t$ that
\[
 tK_t(y)\succeq-I_d,\qquad
 \Sigma_y\succeq \left(h-\frac{h^2}{t}\right)I_d
 =\frac{hs}{t}I_d\succ0.
\]
By the score identities, $J_v=-\E\tr K_v(Y^{(v)})$ for $v>0$.
Expanding the product of the two conditional matrices, we obtain
\[
 \begin{aligned}
 \E\tr\{\Sigma_{Y^{(t)}}\mathcal J_{Y^{(t)}}-I_d\}
 &=h\E\tr\{K_t(Y^{(t)})-K_s(Y^{(s)})\}\\
 &\quad-h^2\E\tr\{K_s(Y^{(s)})K_t(Y^{(t)})\}\\
 &=h(J_s-J_t)-h^2\E\tr\{K_s(Y^{(s)})K_t(Y^{(t)})\}\\
 &=h^2D_{s,t}(Y).
 \end{aligned}
\]
The matrix Cram\'er--Rao inequality~\cite[Theorem~20, (47)]{dct} now yields
\[
 h^2D_{s,t}(Y)=
 \E\tr\{\Sigma_{Y^{(t)}}(\mathcal J_{Y^{(t)}}-\Sigma_{Y^{(t)}}^{-1})\}\ge0.
\]
For a random vector $U$ with density $p_y$, integration by parts gives
\[
 \Cov(\nabla\log p_y(U),U)=-I_d,\qquad
 \Cov(\nabla\log p_y(U))=\mathcal J_y.
\]
Consequently,
\[
 \mathcal J_y-\Sigma_y^{-1}
 =\Cov\bigl(\nabla\log p_y(U)+\Sigma_y^{-1}U\bigr).
\]
If $D_{s,t}(Y)=0$, positive definiteness of $\Sigma_y$ forces this
covariance to vanish for $\law(Y^{(t)})$-almost every $y$. Since $p_y$ is smooth and
strictly positive, $\nabla\log p_y(z)+\Sigma_y^{-1}z$ is constant in $z$
for such $y$. Consequently, $\log p_y$ and hence $\log q_s$ are quadratic.
Since $q_s$ is an integrable density, Gaussian deconvolution shows
that $Y$ is Gaussian, possibly singular.

For fixed $0<s<t$, both $J_s$ and $D_{s,t}$ are continuous under
weak convergence.
\[
 Y_n\Rightarrow Y
 \quad\Longrightarrow\quad
 J_s(Y_n)\to J_s(Y),\qquad D_{s,t}(Y_n)\to D_{s,t}(Y).
\]
Indeed, boundedness and equicontinuity of the Gaussian kernel derivatives
ensure local uniform convergence of the convolutions and their first two
derivatives for fixed $v>0$. The limiting density is positive, so the
scores and Hessians also converge locally uniformly.
With $Y_n^{(v)}=Y_n+N_v$ and $N$ independent of the inputs,
\[
 (Y_n^{(s)},Y_n^{(t)})\Rightarrow(Y^{(s)},Y^{(t)}).
\]
Local uniform convergence and the uniform fourth moment bounds justify
convergence of the expectations in $J_s$ and $D_{s,t}$ by uniform
integrability.

\paragraph{An integrated score bound via the Gaussian Poincar\'e inequality.}
For $0<s<t$, differentiating the convolution gives
\[
 \E[L_s(Y^{(s)})\mid Y^{(t)}]=L_t(Y^{(t)}).
\]
Hence, with $s\vee t=\max\{s,t\}$ and $s\wedge t=\min\{s,t\}$,
\[
 \E L_s(Y^{(s)})^\top L_t(Y^{(t)})=J_{s\vee t},\qquad s,t>0.
\]
For every finite signed measure $\mu$ compactly supported in $(0,\infty)$,
\begin{equation}\label{eq:poincare}
 \E\Big\|\int_0^\infty \bar L_s\dd\mu(s)\Big\|^2
 \ge\iint_{(0,\infty)^2}\big[J_{s\vee t}-(s\wedge t)\E\tr\{K_s(Y^{(s)})K_t(Y^{(t)})\}\big]\dd\mu(s)\dd\mu(t).
\end{equation}
We start with $\mu=\sum_{s\in S}c_s\delta_s$, where $S\subset(0,\infty)$,
$|S|=m<\infty$ and $\delta_s$ denotes the Dirac measure at $s$.
The Gaussian vector $(N_s)_{s\in S}$ admits the representation
\[
 N_s=A_sZ^{(m)},\qquad
 A_s\in\R^{d\times md},\qquad A_s A_t^\top=(s\wedge t)I_d,
 \quad s,t\in S,
\]
where $Z^{(m)}\sim\gamma_{md}$ is independent of $Y$. The random vector $F$,
its conditional mean and its second moment are given by
\[
 F=\sum_{s\in S}c_sL_s(Y^{(s)}),\qquad
 \E[F\mid Y]=\sum_{s\in S}c_s\bar L_s,\qquad
 \E\|F\|^2=\sum_{s,t\in S}c_sc_t J_{s\vee t}.
\]
The Jacobian with respect to $Z^{(m)}$ is
\[
 \nabla_{Z^{(m)}}F=\sum_{s\in S}c_sK_s(Y^{(s)})A_s.
\]
Applying the Gaussian Poincar\'e inequality~\cite[Theorem~3.20]{blm}
componentwise given $Y$ and expanding the sum, we obtain
\[
 \begin{aligned}
 \E\|F-\E[F\mid Y]\|^2
 &\le\sum_{s,t\in S}c_sc_t\E\tr\{K_s(Y^{(s)})A_s A_t^\top K_t(Y^{(t)})\}\\
 &=\sum_{s,t\in S}c_sc_t(s\wedge t)
        \E\tr\{K_s(Y^{(s)})K_t(Y^{(t)})\}.
 \end{aligned}
\]
Together with
\[
 \E\|\E[F\mid Y]\|^2=\E\|F\|^2-\E\|F-\E[F\mid Y]\|^2,
\]
this proves \eqref{eq:poincare} for finitely supported signed measures.

Continuity of Brownian paths, joint smoothness of $q_s$ and the local fourth
moment bounds ensure $L^2$ continuity of $L_s(Y^{(s)})$, $K_s(Y^{(s)})$
and $\bar L_s$. By \eqref{eq:score}, this establishes measurability in
\eqref{eq:residual}. For a finite signed measure $\mu$ supported on a compact set
$K\subset(0,\infty)$, we partition $K$ into finitely many Borel sets
of diameter at most $\delta$ and place the mass of each set at a point
of that set. The resulting discrete measure $\mu_\delta$ satisfies
\[
 \left\|\int_K\bar L_s\dd\mu_\delta(s)-\int_K\bar L_s\dd\mu(s)\right\|_{L^2}
 \le |\mu|(K)\sup_{\substack{s,t\in K\\ |s-t|\le\delta}}
          \|\bar L_s-\bar L_t\|_{L^2}\longrightarrow0,\quad\delta\downarrow0,
\]
where $|\mu|$ is the total variation measure. Uniform continuity of the
kernel on $K\times K$ gives convergence of the double integral in
\eqref{eq:poincare} by the same approximation.

\paragraph{Integration against the Marchenko--Pastur law and Gaussian weak limits.}
For $g\in C^1[0,4]$, the moment recursion for $\nu$ gives
\begin{equation}\label{eq:dd}
 \iint_{[0,4]^2}\frac{g(x)-g(y)}{x-y}\dd\nu(x)\dd\nu(y)
       =\int_0^4 g(x)\dd\nu(x)-g(0).
\end{equation}
The diagonal $x=y$ has measure zero under $\nu\otimes\nu$.
The moments of $\nu$ are the Catalan numbers
\[
 C_j=\int_0^4 x^j\dd\nu(x)=\frac1{j+1}\binom{2j}{j},
 \qquad j\ge0.
\]
For $g(x)=x^n$ with an integer $n\ge1$, the left-hand side of
\eqref{eq:dd} is
\[
 \iint_{[0,4]^2}\sum_{j=0}^{n-1}x^j y^{n-1-j}\dd\nu(x)\dd\nu(y)
 =\sum_{j=0}^{n-1}C_j C_{n-1-j}=C_n.
\]
The last equality follows from the recurrence relation for the Catalan
numbers. Constants cancel, establishing
\eqref{eq:dd} for polynomials. Approximating $g'$ uniformly by polynomials
and integrating ensures uniform convergence of the divided differences.

The identity extends to $g(x)=xf(x)$ for bounded, nonnegative,
nonincreasing $f$ on $[0,4]$. By \eqref{eq:mp-density}, for $0<x<y<4$,
\[
 \frac{g(x)-g(y)}{x-y}
 = f(y)-x\frac{f(x)-f(y)}{y-x},\qquad
 x p_\nu(x)p_\nu(y)\le\pi^{-2}.
\]
With $\|f\|_\infty:=\sup_{x\in[0,4]}|f(x)|$, monotonicity and boundedness
give, for $0<h<4$,
\[
 0\le\int_0^{4-h}(f(x)-f(x+h))\dd x
 =\int_0^h f(x)\dd x-\int_{4-h}^4 f(x)\dd x
 \le h\|f\|_\infty .
\]
Hence, for $0<\delta<4$,
\[
 \begin{aligned}
 &\iint_{\substack{0<x<y<4\\y-x<\delta}}
 x\frac{f(x)-f(y)}{y-x}\dd\nu(x)\dd\nu(y)\\
 &\qquad\le\frac1{\pi^2}\int_0^\delta\frac1h
             \int_0^{4-h}(f(x)-f(x+h))\dd x\dd h
 \le\frac{\delta\|f\|_\infty}{\pi^2}.
 \end{aligned}
\]
In particular the divided difference is integrable; the same estimates
hold for mollifications $f_\eta$ of the constant extension of $f$.
The functions $f_\eta$ are bounded by $\|f\|_\infty$ and converge to
$f$ almost everywhere. We apply \eqref{eq:dd} to $g(x)=xf_\eta(x)$ and use
dominated convergence on $|x-y|\ge\delta$ as $\eta\downarrow0$.
The strip estimate, symmetry and the zero mass of the diagonal ensure
a uniformly vanishing contribution as $\delta\downarrow0$.

We now consider the functions
\[
 f(x)=m_Y(a\sqrt x),\qquad g(x)=x m_Y(a\sqrt x),\qquad 0\le x\le4.
\]
By \eqref{eq:mmse-bound}, $0\le f(x)\le\E\|Y\|^2$. The function $f$ is
nonincreasing: for $0\le u_1<u_2$, the observation
\[
 \frac{u_1}{u_2}(u_2Y+Z)+\sqrt{1-\frac{u_1^2}{u_2^2}}\,Z',
\]
with $Z,Z'\sim\gamma_d$ independent of each other and of $Y$, has the
same conditional law given $Y$ as $u_1Y+Z$. Thus
$m_Y(u_1)\ge m_Y(u_2)$ by the conditional form of Jensen's inequality.

For $0<y<x<4$, with $s=1/(a^2x)$ and $t=1/(a^2y)$,
\eqref{eq:score} and \eqref{eq:delta} yield
\[
 \begin{aligned}
 st\big[J_t-s\E\tr\{K_s(Y^{(s)})K_t(Y^{(t)})\}\big]
 &=st\,\frac{tJ_t-sJ_s}{t-s}+s^2tD_{s,t}(Y)\\
 &=\frac{g(x)-g(y)}{x-y}+s^2tD_{s,t}(Y).
 \end{aligned}
\]
Let $\mu_a$ be the locally finite measure on $(0,\infty)$ obtained
by pushing $(ax)^{-1}\dd\nu(x)$ forward under $x\mapsto1/(a^2x)$ for
$0<x<4$. For $0<\varepsilon<4$ its restriction to
$0<s\le1/(a^2\varepsilon)$ has compact support in $(0,\infty)$.
Changing variables and using \eqref{eq:score}, we obtain
\[
 \begin{aligned}
 \int_{0<s\le 1/(a^2\varepsilon)} \bar L_s\dd\mu_a(s)
 &= -a\int_\varepsilon^4 e_{a\sqrt x}(Y)\dd\nu(x)\\
 &\longrightarrow-b_a(Y)\quad\text{in }L^2,\qquad \varepsilon\downarrow0,
 \end{aligned}
\]
where convergence follows from the estimate for $\|e_u(Y)\|_{L^2}$
immediately after \eqref{eq:residual}. Since
$\dd\mu_a(s)$ corresponds to $as\dd\nu(x)$, we apply
\eqref{eq:poincare} to the truncated measure and use the preceding
identity for the integrand to obtain
\[
 \begin{aligned}
 \E\Big\|a\int_\varepsilon^4 e_{a\sqrt x}(Y)\dd\nu(x)\Big\|^2
 &\ge a^2\iint_{[\varepsilon,4]^2}
            \frac{g(x)-g(y)}{x-y}\dd\nu(x)\dd\nu(y)\\
 &\quad+2\iint_{0<s<t\le1/(a^2\varepsilon)}
          sD_{s,t}(Y)\dd\mu_a(t)\dd\mu_a(s).
 \end{aligned}
\]
By integrability of the divided difference, \eqref{eq:dd} and $g(0)=0$,
\[
 a^2\iint_{[\varepsilon,4]^2}\frac{g(x)-g(y)}{x-y}\dd\nu(x)\dd\nu(y)
 \longrightarrow a^2\int_0^4 x m_Y(a\sqrt x)\dd\nu(x),
 \qquad\varepsilon\downarrow0 .
\]
For the density of $\mu_a$, the same substitution gives
\[
 \frac1{ax}p_\nu(x)|dx|
 =\frac1{\pi\sqrt s}\sqrt{1-\frac1{4a^2s}}\dd s,
 \qquad s>\frac1{4a^2}.
\]
Writing $x_+=\max\{x,0\}$ and applying the monotone convergence theorem
to the nonnegative $D_{s,t}$ term, we find
\begin{equation}\label{eq:strict}
 H_a(Y)\ge 2\iint_{0<s<t<\infty}sD_{s,t}(Y)\dd\mu_a(t)\dd\mu_a(s),
 \qquad
 \dd\mu_a(s)=\frac1{\pi\sqrt s}
       \sqrt{\left(1-\frac1{4a^2s}\right)_+}\dd s .
\end{equation}

The exact deficit formula \eqref{eq:deficit} involves $H_a(Y)$ itself.
The lower bound \eqref{eq:strict} will be used to characterize weak limits.

To this end, we set
$a_0=\inf_{n\ge1}a_n>0$.
The density in \eqref{eq:strict} implies $\mu_a\ge\mu_{a_0}$ for $a\ge a_0$.
For any compact rectangle $\mathcal R$ of positive area in
$1/(4a_0^2)<s<t<\infty$,
\[
 0\le 2\iint_{\mathcal R} sD_{s,t}(Y_n)
         \dd\mu_{a_0}(t)\dd\mu_{a_0}(s)
 \le H_{a_n}(Y_n)\longrightarrow0.
\]
On $\mathcal R$, moment bounds and the positive lower bound on $t-s$
ensure uniform boundedness of $D_{s,t}$ over all input laws.
By weak continuity and dominated convergence, we obtain
\[
 2\iint_{\mathcal R} sD_{s,t}(Y)\dd\mu_{a_0}(t)\dd\mu_{a_0}(s)=0.
\]
For non-Gaussian $Y$, the integrand is strictly positive by \eqref{eq:delta}
and the density of $\mu_{a_0}$ is positive on the rectangle. Therefore, $Y$ is
Gaussian.
\end{proof}

\subsection{Gaussian case and continuity properties}\label{sec:gauss}
For $a>0$ and $v\ge0$, let $q$ be the unique nonnegative solution of
$q(1+q)=a^2v$. We define
\begin{equation}\label{eq:scalar-function}
 f_a(v)=q-\tfrac12\log(1+q).
\end{equation}

The entropic optimal transport value for Gaussian laws admits a closed-form
expression~\cite[Theorem~1 and Remark~1]{janati}. We compute
this value directly in our setting and establish its equality with $U_a(X)$.

\begin{lemma}[Gaussian formulas and bounds at fixed second moment]\label{lem:gaussian}%
\pdfbookmark[3]{Lemma \ref*{lem:gaussian} (Gaussian formulas and bounds at fixed second moment)}{result.gaussian}%
If $X$ is Gaussian with covariance eigenvalues $v_1,\ldots,v_d$, then
$\mathcal F_a(X)=U_a(X)=\sum_{i=1}^d f_a(v_i)$. At fixed $a>0$, equality
$\mathcal F_a=U_a$ for all scalar Gaussians determines $\nu$ uniquely
among probability measures on $[0,4]$, with the integrand in
\eqref{eq:finite} at zero defined by continuity.
For any square-integrable $Y$ with $v=\E\|Y\|^2/d$ and for $u\ge0$ and $a>0$,
\begin{equation}\label{eq:scalar}
 I_Y(u)\le\tfrac d2\log(1+u^2v),\qquad
 \widetilde U_a(Y)\le d f_a(v)/a,\qquad \widetilde U_a(Y)\le \widetilde U_\infty(Y)\le d\sqrt v .
\end{equation}
Equality $\widetilde U_\infty(Y)=d\sqrt v$ holds exactly for $Y\sim\mathcal N(0,vI_d)$.
\end{lemma}

\begin{proof}[Proof of Lemma~\ref{lem:gaussian}]
We first consider $d=1$ and $X\sim\mathcal N(0,v)$ with $v>0$.
For any coupling of $X$ and $Z\sim\gamma_1$, the correlation coefficient is
$\rho=\E XZ/\sqrt v$.
If $|\rho|<1$ and the joint law has a density, the maximum-entropy property of Gaussian distributions
at fixed covariance gives
\[
 I(X;Z)=h(X)+h(Z)-h(X,Z)\ge-\tfrac12\log(1-\rho^2),
\]
with equality when $(X,Z)$ is jointly Gaussian. If the joint law is not absolutely continuous, its mutual information
is infinite. In particular, $I(X;Z)=\infty$ if $|\rho|=1$.
For each $|\rho|<1$, a jointly Gaussian coupling maximizes the
objective among couplings with correlation $\rho$. It therefore
suffices to maximize
\[
 a\sqrt v\,\rho+\tfrac12\log(1-\rho^2)
\]
over $0\le\rho<1$, since replacing $\rho$ by $|\rho|$ cannot decrease
this expression. The derivative vanishes when
\[
 a\sqrt v=\frac{\rho}{1-\rho^2},\qquad
 \rho=\frac{a\sqrt v}{1+q},\qquad
 1-\rho^2=\frac1{1+q},
\]
where $q$ is as in \eqref{eq:scalar-function}. Strict concavity implies
\[
 \begin{aligned}
 \mathcal F_a(X)
 &=\max_{0\le\rho<1}\{a\sqrt v\,\rho+\tfrac12\log(1-\rho^2)\}\\
 &=q-\tfrac12\log(1+q)=f_a(v).
 \end{aligned}
\]
For $v=0$, both $\mathcal F_a(X)$ and $U_a(X)$ vanish. We introduce $c=a^2v$ and
$\eta_\nu(c)=\int_0^4(1+cx)^{-1}\dd\nu(x)$.
With $g(x)=x/(1+cx)$, we have
\[
 \frac{g(x)-g(y)}{x-y}=\frac1{(1+cx)(1+cy)},\qquad
 \eta_\nu(c)^2=\frac{1-\eta_\nu(c)}{c},\quad c>0,
\]
by \eqref{eq:dd}. Hence $c\eta_\nu(c)^2+\eta_\nu(c)=1$ and
$\eta_\nu(c)=1/(1+q)$, where $q(1+q)=c$.
The two functions below are zero at $c=0$ and have the same derivative:
\[
 \begin{aligned}
 \frac{d}{dc}\left[\frac12\int_0^4\frac{\log(1+cx)}{x}\dd\nu(x)\right]
 &=\frac12\eta_\nu(c),\\
 \frac{d}{dc}\big[q-\tfrac12\log(1+q)\big]
 &=\frac1{1+2q}\left(1-\frac1{2(1+q)}\right)
 =\frac1{2(1+q)}.
 \end{aligned}
\]
Thus
\[
 U_a(X)=\frac12\int_0^4\frac{\log(1+cx)}{x}\dd\nu(x)=f_a(v).
\]
With $\log(1+cx)/x$ extended by $c$ at zero, equality for all scalar Gaussians
determines the transform $\eta_\nu(c)$ by differentiation. Since
$\nu$ is supported on $[0,4]$, we may differentiate under the integral
to obtain, for integers $j\ge0$,
\[
 \eta_\nu^{(j)}(0)=(-1)^j j!\int_0^4 x^j\dd\nu(x).
\]
These moments determine a probability measure on the compact interval $[0,4]$.

For Gaussian $X$ with independent coordinates $X_1,\ldots,X_d$,
additivity in the product Gaussian channel yields
\[
 I_X(u)=\sum_{i=1}^d I_{X_i}(u),\qquad
 U_a(X)=\sum_{i=1}^d U_a(X_i).
\]
For any coupling with $Z=(Z_1,\ldots,Z_d)\sim\gamma_d$, independence of
the $X_i$, the chain rule and the data-processing inequality imply
\[
 I(X;Z)=\sum_{i=1}^d I(X_i;Z,X_1,\ldots,X_{i-1})\ge\sum_{i=1}^d I(X_i;Z_i).
\]
Hence
\[
 a\E X^\top Z-I(X;Z)
 \le\sum_{i=1}^d\big[a\E X_iZ_i-I(X_i;Z_i)\big]
 \le\sum_{i=1}^d\mathcal F_a(X_i).
\]
Independent coordinatewise optimal couplings attain the upper bound,
so $\mathcal F_a(X)=\sum_{i=1}^d\mathcal F_a(X_i)$.
Orthogonal changes of coordinates and translations preserve both functionals.
Diagonalizing the covariance proves the claimed formulas, also for singular
Gaussian laws.

For general $Y$, with $Z$ independent of $Y$ and $v=\E\|Y\|^2/d$,
the maximum-entropy property at fixed second moment gives
\[
 \begin{aligned}
 I_Y(u)&=h(uY+Z)-h(Z)\\
 &\le\frac d2\log\left(2\pi e\,\frac{\E\|uY+Z\|^2}{d}\right)
       -\frac d2\log(2\pi e)
 =\frac d2\log(1+u^2v).
 \end{aligned}
\]
Comparing with the law $\mathcal N(0,vI_d)$ in \eqref{eq:finite} and
\eqref{eq:limit} and using \eqref{eq:gaussian-mmse}, we obtain
\[
 \begin{aligned}
 \widetilde U_a(Y)&\le\frac{d f_a(v)}a,\\
 \widetilde U_a(Y)&\le\widetilde U_\infty(Y)
 \le\frac d\pi\int_0^\infty\frac{\log(1+u^2v)}{u^2}\dd u
 =d\sqrt v.
 \end{aligned}
\]
Equality in the last bound forces equality in the maximum-entropy bound
for almost every $u>0$. For any such $u$, $uY+Z$ has law
$\mathcal N(0,(1+u^2v)I_d)$. Gaussian deconvolution then implies
$Y\sim\mathcal N(0,vI_d)$, and the converse follows from
\eqref{eq:gaussian-mmse}.
\end{proof}

\begin{lemma}[Continuity and Lipschitz bounds]\label{lem:cont}%
\pdfbookmark[3]{Lemma \ref*{lem:cont} (Continuity and Lipschitz bounds)}{result.cont}%
Let $Y_n,Y$ be square-integrable random vectors in $\R^d$.
\begin{enumerate}
\renewcommand{\labelenumi}{\textup{(\roman{enumi})}}
\setlength{\itemsep}{2pt}
\item If $Y_n\Rightarrow Y$ as $n\to\infty$ and $\sup_{n\ge1}\E\|Y_n\|^2<\infty$,
then $\widetilde U_a(Y_n)\to\widetilde U_a(Y)$ uniformly in $0<a\le\infty$.
\item For $s>0$, let $q_{n,s}$ and $q_s$ denote the densities of
$Y_n+\sqrt s\,Z$ and $Y+\sqrt s\,Z$, respectively, where $Z\sim\gamma_d$
is independent of the entire family. If $Y_n\to Y$ in $L^2$ as
$n\to\infty$, then
\[
 \nabla\log q_{n,s}(Y_n+\sqrt s\,Z)
 \longrightarrow\nabla\log q_s(Y+\sqrt s\,Z)
 \quad\text{in }L^2,\qquad n\to\infty.
\]
Also $b_a(Y_n)\to b_a(Y)$ in $L^2$ and $H_a(Y_n)\to H_a(Y)$ for fixed $a>0$.
\item Both $G$ and $\mathcal F_a/a$ are $\sqrt d$-Lipschitz in $L^2$.
\end{enumerate}
\end{lemma}

\begin{proof}[Proof of Lemma~\ref{lem:cont}]
In (i) and (ii), we write $C=\sup_{n\ge1}\E\|Y_n\|^2$.
Under either hypothesis, $C<\infty$ and $\E\|Y\|^2\le C$
by lower semicontinuity.

(i) For each $s>0$, the proof of Lemma~\ref{lem:score} establishes that
$J_s$ is continuous under weak convergence. Hence, by \eqref{eq:score},
for $u>0$,
\[
 m_{Y_n}(u)=\frac d{u^2}-\frac{J_{1/u^2}(Y_n)}{u^4}
 \longrightarrow\frac d{u^2}-\frac{J_{1/u^2}(Y)}{u^4}=m_Y(u)
 \quad\text{as }n\to\infty
\]
(see \cite[Theorem~4 and Corollary~3]{wv} for $d=1$).
Using \eqref{eq:limit}, \eqref{eq:immse} and Tonelli's theorem,
\[
 \begin{aligned}
 \sup_{0<a\le\infty}|\widetilde U_a(Y_n)-\widetilde U_a(Y)|
 &\le\frac2\pi\int_0^\infty\frac{|I_{Y_n}(u)-I_Y(u)|}{u^2}\dd u\\
 &\le\frac2\pi\int_0^\infty\frac1{u^2}
       \int_0^u v|m_{Y_n}(v)-m_Y(v)|\dd v\dd u\\
 &=\frac2\pi\int_0^\infty |m_{Y_n}(v)-m_Y(v)|\dd v.
 \end{aligned}
\]
The integrand tends to zero and is dominated by $\min\{C,d/v^2\}$
by \eqref{eq:mmse-bound}. The desired convergence follows.

(ii) For fixed $s>0$, $\nabla\log q_{n,s}\to\nabla\log q_s$ locally
uniformly and $Y_n+\sqrt s\,Z\to Y+\sqrt s\,Z$ in probability.
Hence the scores in (ii) converge in probability. The uniform fourth
moment bound following \eqref{eq:score} implies convergence in $L^2$.
Let $\mathcal A$ be the sigma-field generated by all inputs.
By independence of $Z$, for $s=1/u^2$ and $u>0$ we have
\[
 \begin{aligned}
 e_u(Y_n)&=-s\E[\nabla\log q_{n,s}(Y_n+\sqrt s\,Z)\mid\mathcal A],\\
 e_u(Y)&=-s\E[\nabla\log q_s(Y+\sqrt s\,Z)\mid\mathcal A].
 \end{aligned}
\]
By the contraction of conditional expectation in $L^2$,
\[
 \|e_u(Y_n)-e_u(Y)\|_{L^2}
 \le s\|\nabla\log q_{n,s}(Y_n+\sqrt s\,Z)
           -\nabla\log q_s(Y+\sqrt s\,Z)\|_{L^2}
 \longrightarrow0.
\]
Since $\|e_u(Y_n)\|_{L^2}^2\le m_{Y_n}(u)\le C$,
\[
 \|b_a(Y_n)-b_a(Y)\|_{L^2}
 \le a\int_0^4\|e_{a\sqrt x}(Y_n)-e_{a\sqrt x}(Y)\|_{L^2}\dd\nu(x)
 \longrightarrow0
\]
by dominated convergence. As shown in the proof of (i),
$m_{Y_n}(u)\to m_Y(u)$ for every $u>0$. Since
\[
 0\le x m_{Y_n}(a\sqrt x)\le 4C,\qquad 0\le x\le4,
\]
the dominated convergence theorem, together with the $L^2$-convergence
of $b_a(Y_n)$ and \eqref{eq:gap}, yields
\[
 \begin{aligned}
 H_a(Y_n)
 &=\E\|b_a(Y_n)\|^2-a^2\int_0^4 x m_{Y_n}(a\sqrt x)\dd\nu(x)\\
 &\longrightarrow\E\|b_a(Y)\|^2-a^2\int_0^4 x m_Y(a\sqrt x)\dd\nu(x)
 =H_a(Y).
 \end{aligned}
\]

(iii) Let $X,X'$ be square-integrable random vectors in $\R^d$ defined on
a common probability space. Any coupling of $X$ and $Z\sim\gamma_d$ can be extended to a Markov chain
$Z\to X\to X'$ with prescribed $\law(X,X')$. The data-processing
and Cauchy--Schwarz inequalities yield
\[
 \begin{aligned}
 I(X';Z)&\le I(X;Z),\\
 \E X^\top Z&\le\E (X')^\top Z+\sqrt d\,\|X-X'\|_{L^2},\\
 \E X^\top Z-I(X;Z)/a
 &\le\E (X')^\top Z-I(X';Z)/a+\sqrt d\,\|X-X'\|_{L^2}.
 \end{aligned}
\]
Taking suprema and interchanging $X,X'$, we obtain
\[
 |G(X)-G(X')|\le\sqrt d\,\|X-X'\|_{L^2},\qquad
 \frac{|\mathcal F_a(X)-\mathcal F_a(X')|}a
 \le\sqrt d\,\|X-X'\|_{L^2}.
\]
\end{proof}

\subsection{First variation and integration by parts}\label{sec:variations}
Let $Y,V$ be square-integrable random vectors in $\R^d$ defined on a
common probability space. For $a>0$ and $r\in\R$, the first variation
of $\widetilde U_a$ along $Y+rV$ is given by
\begin{equation}\label{eq:displace}
 \frac{d}{dr}\widetilde U_a(Y+rV)=\E b_a(Y+rV)^\top V.
\end{equation}
Indeed, for $u\ge0$, we define
\[
 S=\begin{pmatrix}Y\\V\end{pmatrix}\in\R^{2d},\qquad
 A=u[I_d\ \ rI_d]\in\R^{d\times 2d}.
\]
With $Z$ independent of $S$, we have $AS=u(Y+rV)$ and $I_{Y+rV}(u)=I(S;AS+Z)$.
The Palomar--Verd\'u formula~\cite[Theorem~1]{pv}
in its real form~\cite[(18)]{pp} states that
\[
 \nabla_A I(S;AS+Z)=\E[(AS-\E[AS\mid AS+Z])S^\top].
\]
For any deterministic $A\in\R^{d\times 2d}$, we write $q_A$ for the
density of $AS+Z$. By \eqref{eq:score} and $\E ZS^\top=0$,
\[
 \nabla_A I(S;AS+Z)=-\E[\nabla\log q_A(AS+Z)S^\top].
\]
If $A_n\to A$, then $A_nS\to AS$ in $L^2$. Lemma~\ref{lem:cont}(ii)
with $s=1$ and the Cauchy--Schwarz inequality imply continuity of
the gradient in $A$. Centering $S$ only translates the output.
The chain rule along $A=u[I_d\ \ rI_d]$ now yields
\[
 \begin{aligned}
 \frac{d}{dr}I_{Y+rV}(u)
 &=u^2\E V^\top\bigl(Y+rV-\E[Y+rV\mid u(Y+rV)+Z]\bigr)\\
 &=u^2\E V^\top e_u(Y+rV),
 \end{aligned}
\]
where the last equality uses independence of $Z$ and $(Y,V)$.
For $u=a\sqrt x$ and $x>0$, by the Cauchy--Schwarz inequality and
\eqref{eq:residual}, we have
\[
 \begin{aligned}
 \frac1{ax}\left|\frac{d}{dr}I_{Y+rV}(a\sqrt x)\right|
 &\le a\|V\|_{L^2}\|e_{a\sqrt x}(Y+rV)\|_{L^2}\\
 &\le a\|V\|_{L^2}(\|Y\|_{L^2}+|r|\|V\|_{L^2}).
 \end{aligned}
\]
This bound is uniform in $x\in(0,4]$ and locally uniform in $r$.
We may therefore differentiate under the integral to obtain
\[
 \frac{d}{dr}\widetilde U_a(Y+rV)
 =a\int_0^4\E V^\top e_{a\sqrt x}(Y+rV)\dd\nu(x)
 =\E V^\top b_a(Y+rV),
\]
proving \eqref{eq:displace}.

If a square-integrable random vector $\xi$ in $\R^d$ on the same
probability space as $Y$ satisfies
$\E\xi^\top v(Y)=\E\operatorname{div}v(Y)$ for all $C^1$ vector fields
$v\colon\R^d\to\R^d$ with bounded derivative, then
\begin{equation}\label{eq:ibp}
 \frac1a\E\xi^\top b_a(Y)=d-\E\|b_a(Y)\|^2+H_a(Y).
\end{equation}
For $u>0$ and $W=uY+Z$, we write $f$ for the conditional mean function,
$f(W)=\E[Y\mid W]$, and use its truncations $f_j(w)=f(w)\Ind_{\{\|f(w)\|\le j\}}$
for integers $j\ge1$. The fields
$v_j(y)=y-\E f_j(uy+Z)$ have bounded derivatives by differentiation
of the Gaussian kernel. By the contraction of conditional expectation,
\[
 \|v_j(Y)-e_u(Y)\|_{L^2}\le\|f_j(W)-f(W)\|_{L^2}\longrightarrow0,
 \qquad j\to\infty.
\]
Differentiating the kernel also gives
\[
 \operatorname{div}v_j(y)=d-u\E Z^\top f_j(uy+Z).
\]
By the integration-by-parts hypothesis,
\[
 \E\xi^\top e_u(Y)
 =\lim_{j\to\infty}\E\xi^\top v_j(Y)
 =d-u\E Z^\top f(W).
\]
By conditional expectation and independence of the noise,
\[
 \begin{aligned}
 \E Z^\top f(W)
 &=\E W^\top f(W)-u\E Y^\top f(W)\\
 &=\E W^\top Y-u\E\|f(W)\|^2
 =u\big(\E\|Y\|^2-\E\|f(W)\|^2\big)
 =u m_Y(u).
 \end{aligned}
\]
Substituting $u=a\sqrt x$, integrating with respect to $\nu$ and using
\eqref{eq:residual} and \eqref{eq:gap}, we obtain
\[
 \frac1a\E\xi^\top b_a(Y)
 =d-a^2\int_0^4 x m_Y(a\sqrt x)\dd\nu(x)
 =d-\E\|b_a(Y)\|^2+H_a(Y).
\]
This proves \eqref{eq:ibp}.

\subsection{Lower entropic bound: monotone interpolation and Gaussian weak limits}\label{sec:comparison}
Throughout the interpolation argument, the square-integrable random vector
$X$ and the parameter $a>0$ are fixed. We interpolate between
$\widetilde U_a(X)$ and $\mathcal F_a(X)/a$ by optimizing over a
second random vector $Y$, with $Y_t^\star$ denoting the second coordinate
of a maximizing coupling in \eqref{eq:value} below.
As $t\downarrow0$, the relative entropy
penalty forces the optimizer $Y_t^\star$ to approach $X$ in $L^2$.
As $t\to\infty$, the law of $Y_t^\star/t$ approaches $\gamma_d$,
the prescribed second marginal in \eqref{eq:entropic-value}.

For $t>0$, with $\Pi_t=\law(X,X+\sqrt{t/a}\,Z)$ and $Z$ independent
of $X$, we define
\begin{equation}\label{eq:value}
 V_a(t)=\sup_P B_t(P),\qquad
 B_t(P)=\widetilde U_a(Y)-\frac1a\KL(P\Vert\Pi_t)-\frac{dt}2 ,
\end{equation}
over $P=\law(X,Y)$ with fixed first marginal $\law(X)$ and $Y\in L^2$.
Since $B_t(\Pi_t)$ is finite and $B_t(P)=-\infty$ when
$\KL(P\Vert\Pi_t)=\infty$, we may restrict the supremum to laws of
finite relative entropy with respect to $\Pi_t$.

\begin{proposition}[Monotone interpolation and deficit formula]\label{prop:interpolation}%
\pdfbookmark[3]{Proposition \ref*{prop:interpolation} (Monotone interpolation and deficit formula)}{result.interpolation}%
For $X\in L^2$ and $a>0$, \eqref{eq:value} has a unique maximizing joint law
$P_t=\law(X,Y_t^\star)$ for each $t>0$. Then $V_a\in C^1(0,\infty)$ and
\begin{equation}\label{eq:interpolation}
 2V_a'(t)=H_a(Y_t^\star)\ge0,\qquad
 \lim_{t\downarrow0}V_a(t)=\widetilde U_a(X),\qquad
 0\le\frac{\mathcal F_a(X)}a-V_a(t)\le\frac{\E\|X-\E X\|^2}{2t}.
\end{equation}
In particular, $\lim_{t\to\infty} V_a(t)=\mathcal F_a(X)/a$ and
\begin{equation}\label{eq:deficit}
 \Delta_a^-(X)=\frac12\int_0^\infty H_a(Y_t^\star)\dd t .
\end{equation}
For Gaussian $X$, $V_a$ is constant. Otherwise $V_a'(t)>0$ for every $t>0$.
\end{proposition}

\begin{proof}[Proof of Proposition~\ref{prop:interpolation}]
With $C(P)=\E\|Y-X\|^2$, we compare the conditional Gaussian densities
to obtain, for $\KL(P\Vert\Pi_t)<\infty$,
\[
 \begin{aligned}
 \frac1a\KL(P\Vert\Pi_t)
 &=\frac1a\KL(P\Vert\Pi_{2t})+\frac1a\E\log\frac{d\Pi_{2t}}{d\Pi_t}(X,Y)\\
 &=\frac1a\KL(P\Vert\Pi_{2t})+\frac{C(P)}{4t}-\frac{d\log2}{2a}.
 \end{aligned}
\]
By \eqref{eq:scalar},
\[
 B_t(P)+dt/2\le\sqrt d\,(\|X\|_{L^2}+\sqrt{C(P)})-\frac{C(P)}{4t}
                  +\frac{d\log2}{2a}.
\]
Since $B_t(\Pi_t)+dt/2=\widetilde U_a(X+\sqrt{t/a}\,Z)\ge0$,
the quadratic bound in $\sqrt{C(P)}$ bounds $C(P)$ uniformly for
$B_t(P)\ge B_t(\Pi_t)-1$ and $t$ in any compact subinterval of
$(0,\infty)$. Hence a maximizing sequence has uniformly bounded
second moments and is tight. Any subsequential weak limit retains the
prescribed first marginal and inherits the moment bound by lower
semicontinuity. Lemma~\ref{lem:cont}(i) and lower semicontinuity
of $\KL$ now imply that the limit attains the supremum.
Output entropy is concave in the input law, so $\widetilde U_a$ is
concave in that law. Uniqueness of the maximizer follows from strict convexity
of $\KL$ on its finite domain.

\paragraph{Differentiability of the optimal value.}
For any $P$ of finite relative entropy and $r,t>0$,
\[
 B_r(P)-B_t(P)=\frac{C(P)}2\left(\frac1t-\frac1r\right)
 -\frac d{2a}\log\frac rt-\frac d2(r-t).
\]
Let $t_n\to t>0$ as $n\to\infty$. The laws $P_{t_n}$ are tight.
Along any subsequence with $P_{t_n}\Rightarrow P$,
Lemma~\ref{lem:cont}(i) and joint lower semicontinuity of relative entropy
imply
\[
 \begin{aligned}
 V_a(t)&=\lim_{n\to\infty}B_{t_n}(P_t)\le\liminf_{n\to\infty}V_a(t_n)\\
 &\le\limsup_{n\to\infty}V_a(t_n)\le B_t(P)\le V_a(t).
 \end{aligned}
\]
By uniqueness, $P=P_t$. With $P_{t_n}=\law(X,Y_{t_n}^\star)$,
we obtain along this subsequence
\[
 \begin{aligned}
 \frac1a\KL(P_{t_n}\Vert\Pi_{t_n})
 &=\widetilde U_a(Y_{t_n}^\star)-\frac{dt_n}2-V_a(t_n)\\
 &\longrightarrow\widetilde U_a(Y_t^\star)-\frac{dt}2-V_a(t)
 =\frac1a\KL(P_t\Vert\Pi_t).
 \end{aligned}
\]
In particular,
\[
 \frac1a\KL(P_{t_n}\Vert\Pi_{2t_n})+\frac{C(P_{t_n})}{4t_n}
 \longrightarrow
 \frac1a\KL(P_t\Vert\Pi_{2t})+\frac{C(P_t)}{4t}.
\]
Both terms are jointly lower semicontinuous in $(P,t)$, so each
converges. Since every subsequential weak limit is $P_t$,
$C(P_{t_n})\to C(P_t)$ for the full sequence.

For $r>0$, optimality implies
\[
 B_r(P_t)-B_t(P_t)\le V_a(r)-V_a(t)\le B_r(P_r)-B_t(P_r).
\]
Taking difference quotients as $r\to t$ and using continuity of $C(P_t)$
yields
\begin{equation}\label{eq:mono}
 2V_a'(t)=C(P_t)/t^2-d/(at)-d .
\end{equation}
The right-hand side is continuous in $t>0$.

For the remainder of this argument, we write $Y=Y_t^\star$,
$b=b_a(Y)$ and $\xi=a((Y-X)/t-b)$. Let
$v\colon\R^d\times\R^d\to\R^d$ be a measurable vector field with
$v(X,Y)\in L^2$, such that $v(x,\cdot)$ is of class $C^1$ with uniformly
bounded derivative. The perturbed law is $P_{t,h}=\law(X,Y+h v(X,Y))$.
For small $|h|$, $y\mapsto y+h v(x,y)$ is a diffeomorphism by the
uniform bound on the derivative and the contraction mapping theorem.
Since $P_t\ll\Pi_t$, we can change variables conditionally on $X$ to obtain
\[
 \begin{aligned}
 &\KL(P_{t,h}\Vert\Pi_t)-\KL(P_t\Vert\Pi_t)\\
 &\quad=\frac{a}{2t}\E\big[2h(Y-X)^\top v+h^2\|v\|^2\big]
    -\E\log\det(I_d+hD_yv),
 \end{aligned}
\]
where $v$ and its Jacobian in the second variable are evaluated
at $(X,Y)$. The derivative of the log determinant is uniformly bounded
near $h=0$ and equals $\operatorname{div}_y v(X,Y)$ there.
Differentiating at the maximum and using \eqref{eq:displace}, we find
\[
 \begin{aligned}
 0=\left.\frac{d}{dh}B_t(P_{t,h})\right|_{h=0}
 &=\E b^\top v-\frac1t\E(Y-X)^\top v
   +\frac1a\E\operatorname{div}_y v(X,Y).
 \end{aligned}
\]
Equivalently,
\begin{equation}\label{eq:stationarity}
 \E\xi^\top v(X,Y)=\E\operatorname{div}_y v(X,Y).
\end{equation}
For fields depending only on $y$, this is the hypothesis of \eqref{eq:ibp}.
Taking $v(x,y)=y-x$ gives $\E\xi^\top(Y-X)=d$. Therefore
\[
 \begin{aligned}
 C(P_t)/t^2
 &=\frac1{at}\E\xi^\top(Y-X)+\frac1t\E b^\top(Y-X)\\
 &=\frac{d}{at}+\frac1a\E\xi^\top b+\E\|b\|^2
 =\frac{d}{at}+d+H_a(Y),
 \end{aligned}
\]
where the last equality uses \eqref{eq:ibp}. Substituting in
\eqref{eq:mono}, we obtain
\[
 2V_a'(t)=H_a(Y_t^\star)\ge0
\]
by Lemma~\ref{lem:score}.

\paragraph{Endpoint limits and deficit formula.}
The quadratic bound at the start of the proof implies
\[
 C(P_t)\le4t\left(\sqrt d\,\|X\|_{L^2}
       +\sqrt d\sqrt{C(P_t)}+\frac{d\log2}{2a}\right).
\]
Solving this inequality, we obtain $\sqrt{C(P_t)}\le c(\sqrt t+t)$
with $c$ depending only on $a,d,\|X\|_{L^2}$.
In particular, $Y_t^\star\to X$ in $L^2$ under the maximizing coupling
as $t\downarrow0$. Evaluating the objective at $\Pi_t$ gives the lower
bound. The upper bound follows from the nonnegativity of relative
entropy and of $dt/2$.
\[
 \widetilde U_a(X+\sqrt{t/a}\,Z)-\frac{dt}2
 \le V_a(t)\le\widetilde U_a(Y_t^\star).
\]
Both bounds converge to $\widetilde U_a(X)$ by Lemma~\ref{lem:cont}(i),
so $V_a(0+)=\widetilde U_a(X)$.

For $P=\law(X,Y)$ with $\KL(P\Vert\Pi_t)<\infty$ and $s=t(t+1/a)$,
the logarithm of the ratio of the conditional Gaussian densities is
\[
 \log\frac{d(\law(X)\otimes\mathcal N(0,sI_d))}{d\Pi_t}(x,y)
 =\frac d2\log\frac{t}{as}+\frac{a}{2t}\|y-x\|^2-\frac{\|y\|^2}{2s}.
\]
Since $X,Y\in L^2$, this logarithmic density ratio is $P$-integrable. Hence
\[
 \KL\bigl(P\Vert\law(X)\otimes\mathcal N(0,sI_d)\bigr)<\infty.
\]
By the chain rule for relative entropy,
\[
 \begin{aligned}
 \frac1a\KL(P\Vert\Pi_t)
 &=\frac1a I(X;Y)+\frac1a\KL(\law(Y)\Vert\mathcal N(0,sI_d))\\
 &\quad+\frac d{2a}\log\frac{t}{as}+\frac{C(P)}{2t}-\frac{\E\|Y\|^2}{2as}.
 \end{aligned}
\]
By \eqref{eq:scalar-function}, the value of $q$ at $v=s$ is $at$, and
\[
 \begin{aligned}
 f_a(s)&=at-\tfrac12\log(1+at),\\
 f_a'(s)&=\frac{a^2}{2(1+at)}=\frac a{2t}-\frac1{2s},\\
 f_a(s)-sf_a'(s)&=\frac{at}{2}-\frac12\log(1+at).
 \end{aligned}
\]
Using these identities, $C(P)=\E\|X\|^2+\E\|Y\|^2-2\E X^\top Y$
and invariance of mutual information under scaling of $Y$, we obtain
\begin{equation}\label{eq:end}
 \begin{aligned}
 B_t(P)&=\E X^\top(Y/t)-I(X;Y/t)/a-\E\|X\|^2/(2t)-\mathcal D_t(Y),\\
 a\mathcal D_t(Y)&=\KL(\law(Y)\Vert\mathcal N(0,sI_d))
 +\big[d f_a(s)+f_a'(s)(\E\|Y\|^2-ds)-U_a(Y)\big].
 \end{aligned}
\end{equation}
The function $f_a$ is concave since its derivative at $v\ge0$ is
$a^2/(2(1+q))$ and $q$ increases with $v$. By \eqref{eq:scalar},
\[
 U_a(Y)\le d f_a(\E\|Y\|^2/d)
       \le d f_a(s)+f_a'(s)(\E\|Y\|^2-ds).
\]
Thus both terms in the expression for $a\mathcal D_t(Y)$ are nonnegative.

For $\widehat Y_t=Y_t^\star/t$, the estimate on $C(P_t)$ implies
$\|\widehat Y_t\|_{L^2}=O(1)$ as $t\to\infty$.
Since $V_a(t)\ge\widetilde U_a(X)\ge0$, \eqref{eq:end} yields
\[
 0\le\mathcal D_t(Y_t^\star)\le\E X^\top\widehat Y_t
 \le\|X\|_{L^2}\|\widehat Y_t\|_{L^2}=O(1).
\]
In particular, the expression in square brackets in \eqref{eq:end}
remains bounded as $t\to\infty$.
Dividing it by $at$ and using the scaling identity in
Section~\ref{sec:finite}, we obtain
\[
 \begin{aligned}
 \widetilde U_{at}(\widehat Y_t)
 &=\frac{U_a(Y_t^\star)}{at}\\
 &=\frac d2-\frac{d\log(1+at)}{2at}
    +\frac{at}{2(1+at)}\E\|\widehat Y_t\|^2+O(t^{-1})\\
 &=\tfrac12(d+\E\|\widehat Y_t\|^2)+o(1),\qquad t\to\infty.
 \end{aligned}
\]
Let $t_n\to\infty$ with $\widehat Y_{t_n}\Rightarrow\widehat Y_\infty$
as $n\to\infty$. By Lemma~\ref{lem:cont}(i) and \eqref{eq:limit},
\[
 \widetilde U_{at_n}(\widehat Y_{t_n})
 \longrightarrow\widetilde U_\infty(\widehat Y_\infty).
\]
The preceding expansion shows that the sequence
$\E\|\widehat Y_{t_n}\|^2$ has a finite limit.
By lower semicontinuity and \eqref{eq:scalar},
\[
 \begin{aligned}
 d+\E\|\widehat Y_\infty\|^2
 &\le d+\lim_{n\to\infty}\E\|\widehat Y_{t_n}\|^2
 =2\widetilde U_\infty(\widehat Y_\infty)\\
 &\le 2\sqrt d\,\|\widehat Y_\infty\|_{L^2}\le d+\E\|\widehat Y_\infty\|^2.
 \end{aligned}
\]
Equality in the last inequality requires $\E\|\widehat Y_\infty\|^2=d$.
By Lemma~\ref{lem:gaussian}, equality in the preceding inequality gives
$\widehat Y_\infty\sim\gamma_d$. Hence
\[
 \widehat Y_{t_n}\Rightarrow\widehat Y_\infty\sim\gamma_d,\qquad
 \E\|\widehat Y_{t_n}\|^2\to d
 \quad\Longrightarrow\quad
 W_2(\law(\widehat Y_{t_n}),\gamma_d)\to0.
\]
Tightness and the same argument for every convergent subsequence imply
$W_2(\law(\widehat Y_t),\gamma_d)\to0$ as $t\to\infty$.

By disintegration of an optimal quadratic coupling of
$\law(\widehat Y_t)$ and $\gamma_d$, we extend $(X,\widehat Y_t)$ by
$Z_t\sim\gamma_d$ so that $X\to\widehat Y_t\to Z_t$ is a Markov chain and
$\|\widehat Y_t-Z_t\|_{L^2}=W_2(\law(\widehat Y_t),\gamma_d)$.
By \eqref{eq:end}, the data-processing inequality and the Cauchy--Schwarz inequality,
\[
 \begin{aligned}
 V_a(t)&\le\E X^\top\widehat Y_t-I(X;\widehat Y_t)/a\\
 &\le\E X^\top Z_t-I(X;Z_t)/a
       +\|X\|_{L^2}W_2(\law(\widehat Y_t),\gamma_d)\\
 &\le\mathcal F_a(X)/a+\|X\|_{L^2}W_2(\law(\widehat Y_t),\gamma_d).
 \end{aligned}
\]
Letting $t\to\infty$ and using monotonicity, we conclude that
$V_a(t)\le\mathcal F_a(X)/a$ for every $t>0$.

Conversely, for any coupling of $X$ and $Z\sim\gamma_d$ with
$I(X;Z)<\infty$, the choice $Y=\sqrt s\,Z$ satisfies $\mathcal D_t(Y)=0$ and yields
\[
 V_a(t)\ge\sqrt{1+1/(at)}\,\E X^\top Z-I(X;Z)/a-\E\|X\|^2/(2t).
\]
Reflection of $Z$ preserves mutual information, so it suffices to
consider $\E X^\top Z\ge0$. Translating $X,Y$ together preserves
\eqref{eq:value}, and $\mathcal F_a$ is translation invariant.
Centering $X$ and taking the supremum over couplings, we obtain
\[
 \frac{\mathcal F_a(X)}a-\frac{\E\|X-\E X\|^2}{2t}
 \le V_a(t)\le\frac{\mathcal F_a(X)}a.
\]
This proves the error bound in \eqref{eq:interpolation} and the limit
at infinity. By the derivative identity and both endpoint limits,
\[
 \frac12\int_0^\infty H_a(Y_t^\star)\dd t
 =\lim_{t\to\infty}V_a(t)-\lim_{t\downarrow0}V_a(t)
 =\frac{\mathcal F_a(X)-U_a(X)}a=\Delta_a^-(X).
\]
This proves \eqref{eq:deficit}.

\paragraph{Strict monotonicity for non-Gaussian inputs.}
For Gaussian $X$, the endpoints coincide by Lemma~\ref{lem:gaussian}.
Conversely, if $V_a'(t)=0$, Lemma~\ref{lem:score} implies that
$Y=Y_t^\star$ is Gaussian. For Gaussian $Y$ with mean $m$ and covariance $\Sigma$,
the Gaussian conditional mean gives
\[
 \begin{aligned}
 \E[Y\mid uY+Z]
 &=m+u\Sigma(I_d+u^2\Sigma)^{-1}(u(Y-m)+Z),\\
 e_u(Y)&=(I_d+u^2\Sigma)^{-1}(Y-m).
 \end{aligned}
\]
Hence by \eqref{eq:residual},
\[
 b_a(Y)=B(Y-m),\qquad B=a\int_0^4(I_d+a^2x\Sigma)^{-1}\dd\nu(x).
\]
Finite relative entropy ensures the existence of conditional densities $p_x$ of $Y$ given
$X=x$. For each ball centered at zero of positive integer radius,
we choose a countable family dense in the $C^1$ norm among smooth
vector fields compactly supported in that ball. Testing
\eqref{eq:stationarity} with products of these fields and arbitrary
bounded measurable functions of $X$ gives the conditional identity
outside a common null set. By local integrability, it extends to every
smooth compactly supported field. Thus, for $\law(X)$-almost every $x$, we have
in the sense of distributions
\[
 \nabla p_x(y)=-a[(y-x)/t-B(y-m)]p_x(y).
\]
After multiplication by an integrating factor, the resulting locally
integrable function has zero distributional gradient. Since $\R^d$ is connected, this function
is constant almost everywhere. The constant is positive because $p_x$ is a
probability density. Consequently,
\[
 p_x(y)\propto
 \exp\left\{\tfrac a2(y-m)^\top B(y-m)-\tfrac a{2t}\|y-x\|^2\right\}.
\]
The symmetric matrix $A=I_d-tB$ is positive definite by integrability.
Completing the square, we find
\[
 \law(Y\mid X=x)=\mathcal N\big(m+A^{-1}(x-m),(t/a)A^{-1}\big).
\]
Equivalently, $Y$ has the law of
$m+A^{-1}(X-m)+\sqrt{t/a}\,A^{-1/2}Z$ with independent $Z\sim\gamma_d$.
Since $Y$ is Gaussian, deconvolution shows that $X$ is Gaussian.
\end{proof}

\begin{proof}[Proof of Theorem~\ref{thm:limits}, Gaussian limits]%
\pdfbookmark[3]{Proof of Theorem \ref*{thm:limits} (Gaussian limits)}{result.gaussianlimits}%
Let $X_n\Rightarrow X$ as $n\to\infty$. Suppose $a_n>0$,
$\limsup_{n\to\infty}a_n>0$ and $\Delta_{a_n}^-(X_n)\to0$
as $n\to\infty$. We may pass to a subsequence with $\inf_{n\ge1}a_n>0$.

Let $(X_n,Y_{n,t}^\star)$ have the maximizing law in \eqref{eq:value}
for $(X_n,a_n)$. For $r_n=\sqrt{\Delta_{a_n}^-(X_n)}+1/n$,
\eqref{eq:deficit} gives
\[
 \int_{r_n}^{2r_n}H_{a_n}(Y_{n,t}^\star)\dd t
 \le2\Delta_{a_n}^-(X_n)<2r_n^2.
\]
Consequently, some $t_n\in(r_n,2r_n)$ satisfies
$H_{a_n}(Y_{n,t_n}^\star)<2r_n$. Writing $Y_n=Y_{n,t_n}^\star$, we use
$r_n\to0$ and $\inf_{n\ge1}a_n>0$ to obtain
\[
 0\le t_n^2H_{a_n}(Y_n)+dt_n/a_n+dt_n^2
 \le8r_n^3+\frac{2dr_n}{a_n}+4dr_n^2\longrightarrow0.
\]
By \eqref{eq:mono} and the derivative identity in \eqref{eq:interpolation},
\begin{equation}\label{eq:touch}
 \E\|Y_n-X_n\|^2=t_n^2H_{a_n}(Y_n)+dt_n/a_n+dt_n^2\xrightarrow{n\to\infty}0 .
\end{equation}
It follows that
\[
 Y_n\Rightarrow X,\qquad 0\le H_{a_n}(Y_n)<2r_n\to0,
 \qquad n\to\infty.
\]
Lemma~\ref{lem:score} shows that $X$ is Gaussian.

If $\Delta_\infty^-(X_n)\to0$ as $n\to\infty$, then
\eqref{eq:finite-deficits}--\eqref{eq:limiting-deficits} and the limits
\eqref{eq:limit}--\eqref{eq:entropic-limit} allow us to choose, for each $n$,
a parameter $a_n\ge n$ such that
\[
 |\Delta_{a_n}^-(X_n)-\Delta_\infty^-(X_n)|\le1/n.
\]
In particular,
\[
 0\le\Delta_{a_n}^-(X_n)\le\Delta_\infty^-(X_n)+1/n\longrightarrow0.
\]
The first part of the proof now implies that $X$ is Gaussian.
\end{proof}

\subsection{Upper entropic bound: conditional transport and weak~convergence~to~point~masses}\label{sec:reverse}

For $Z\sim\gamma_d$ independent of $X$, we define $\beta(r)=G(X+rZ)$ for
$r\ge0$ and recall that $I_X(1/r)=I(X;X+rZ)$ for $r>0$.
For $a>0$ and $r>0$, we claim
\begin{equation}\label{eq:lower}
 \frac{\mathcal F_a(X)}a\le\beta(1/a)-d/a,\qquad
 \beta(r)-dr\le d\int_r^\infty(1-e^{-I_X(1/t)/d})\dd t.
\end{equation}

For $I(X;\widetilde Z)<\infty$, the following estimate is a
consequence of the conditional transport inequality of Bai, Wu and
\"Ozg\"ur~\cite[Definition~2.3 and
Theorem~2.3]{bwo}. In fact, for every coupling of $X$ and
$\widetilde Z\sim\gamma_d$ and every $r\ge0$,
\begin{equation}\label{eq:beta}
 \beta(r)\ge\E X^\top\widetilde Z+rd e^{-I(X;\widetilde Z)/d}.
\end{equation}
We give a direct proof that also identifies the equality case needed
below. For a square-integrable $V$ with $m_2=\E\|V\|^2$ and
$D=\KL(\law(V)\Vert\gamma_d)<\infty$, the Gaussian Talagrand
inequality~\cite[Proposition~2.1]{bwo} applied to $V/s$, $s>0$, yields
\[
 \begin{aligned}
 m_2+ds^2-2sG(V)
 &=s^2 W_2^2(\law(V/s),\gamma_d)\\
 &\le 2s^2\KL(\law(V/s)\Vert\gamma_d)\\
 &=2s^2(D+d\log s)+(1-s^2)m_2.
 \end{aligned}
\]
The last equality follows by comparing the Gaussian densities.
Consequently,
\[
 G(V)\ge s\left(\frac{d+m_2}{2}-D-d\log s\right),
\]
with equality exactly when $V\sim\mathcal N(m,s^2I_d)$ for some $m\in\R^d$.

Suppose first that $X$ has finite support and $I=I(X;\widetilde Z)<\infty$.
For each atom $x$, we couple $\widetilde Z$ conditionally on $X=x$
to $Z\sim\gamma_d$ by an optimal quadratic coupling. Then $Z$ is
independent of $X$. Since
\[
 \E\|\widetilde Z\|^2=d,\qquad
 \E\KL(\law(\widetilde Z\mid X)\Vert\gamma_d)=I,
\]
averaging the preceding bound over $x$ with the same $s$ gives
\[
 \E Z^\top\widetilde Z\ge s(d-I-d\log s).
\]
Taking $s=e^{-I/d}$ and using
$\beta(r)\ge\E(X+rZ)^\top\widetilde Z$ proves \eqref{eq:beta}.

For general $X$ and finite $I$, we choose finite-valued approximations
$X_n=f_n(X)\to X$ in $L^2$. With $Z$ independent of $(X,\widetilde Z)$,
the finite-support case and the data-processing inequality give
\[
 G(X_n+rZ)\ge\E X_n^\top\widetilde Z+rd e^{-I(X_n;\widetilde Z)/d}
 \ge\E X_n^\top\widetilde Z+rd e^{-I/d}.
\]
The left side depends only on the law of $X_n+rZ$.
Lemma~\ref{lem:cont}(iii) and the Cauchy--Schwarz inequality justify
passing to the limit. If $I=+\infty$, the same independent noise
gives $\beta(r)\ge\E(X+rZ)^\top\widetilde Z=\E X^\top\widetilde Z$.

At $r=1/a$, the inequality $e^{-x}\ge1-x$ implies
\[
 \beta(1/a)\ge\E X^\top\widetilde Z+\frac da e^{-I(X;\widetilde Z)/d}
 \ge\E X^\top\widetilde Z+\frac da-\frac{I(X;\widetilde Z)}a .
\]
Taking the supremum over couplings gives the first bound in \eqref{eq:lower}.

By Lemma~\ref{lem:cont}(iii),
\[
 |\beta(t)-\beta(r)|\le\sqrt d\,\|(t-r)Z\|_{L^2}=d|t-r|,
 \qquad t,r\ge0.
\]
For $r>0$, the law of $X+rZ$ has a positive density. By the quadratic
optimal transport theorem~\cite{brenier,mccann}, there is a convex
function $\Psi_r$ such that $S_r=\nabla\Psi_r$ transports this law
optimally to $\gamma_d$. With $\widetilde Z=S_r(X+rZ)$ we have
\[
 \E(X+rZ)^\top\widetilde Z=\beta(r),\qquad
 I(X;\widetilde Z)\le I_X(1/r)<\infty
\]
by optimality and the data-processing inequality. For $t\ge0$,
\[
 \beta(t)\ge\E(X+tZ)^\top\widetilde Z
 =\beta(r)+(t-r)\E Z^\top\widetilde Z .
\]
At every point of differentiability $r>0$, the slope of this affine
function equals $\beta'(r)$. By \eqref{eq:beta},
\[
 \beta'(r)=\E Z^\top\widetilde Z
 =\frac{\beta(r)-\E X^\top\widetilde Z}{r}
 \ge de^{-I(X;\widetilde Z)/d}\ge de^{-I_X(1/r)/d}.
\]
Since $\beta$ is Lipschitz, we obtain
\begin{equation}\label{eq:beta-derivative}
 \beta'(r)\ge de^{-I_X(1/r)/d}
 \qquad\text{for almost every }r>0.
\end{equation}

Inequality \eqref{eq:beta-derivative} also follows from the dimensional
evolution variational inequality of Erbar, Kuwada and
Sturm~\cite[Theorem~2, (1.4)]{eks} applied to the heat flow with
generator given by the Laplacian $\Delta$ at time $r^2/2$, with comparison measure $\gamma_d$.

Testing with $\widetilde Z=Z$ and applying the Cauchy--Schwarz inequality
give
\[
 dr\le\beta(r)\le\sqrt{d(\E\|X\|^2+dr^2)}.
\]
In particular,
\[
 0\le\beta(r)-dr\le\frac{d\E\|X\|^2}{\sqrt{d(\E\|X\|^2+dr^2)}+dr}
 \longrightarrow0
\]
as $r\to\infty$. Since $\beta$ is Lipschitz, \eqref{eq:beta-derivative}
implies, for $T>r>0$,
\[
 \begin{aligned}
 \beta(r)-dr-(\beta(T)-dT)
 &=\int_r^T(d-\beta'(t))\dd t\\
 &\le d\int_r^T(1-e^{-I_X(1/t)/d})\dd t .
 \end{aligned}
\]
Letting $T\to\infty$ proves the second bound in \eqref{eq:lower}.
It extends to $r=0$ by continuity and monotone convergence.
Since $\beta(0)=G(X)$, the substitution $u=1/t$ and \eqref{eq:immse}
yield the dimensional refinement
\[
 G(X)\le d\int_0^\infty\big(1-e^{-I_X(u)/d}\big)\,\frac{du}{u^2}\le M(X).
\]
The second inequality is strict for nonconstant $X$, since then
$I_X(u)>0$ for $u>0$ and $d(1-e^{-v/d})<v$ for $v>0$.

\paragraph{Equality in the dimensional bound.}
We show that equality in the second bound in \eqref{eq:lower} at
any $r\ge0$, in particular in the first inequality of the preceding
display at $r=0$, holds exactly for
$X\sim\mathcal N(m,\sigma^2I_d)$ with $\sigma\ge0$.
Indeed, equality at $r_0\ge0$ forces equality in
\eqref{eq:beta-derivative} for almost every $r>r_0$.
We fix such a differentiability point and use the optimal map $S_r$
above. Given $X=x$, the map
\[
 z\longmapsto S_r(x+rz)=\nabla_z\big[\Psi_r(x+rz)/r\big]
\]
is the gradient of a convex function. Hence it couples $\gamma_d$
optimally to $\law(\widetilde Z\mid X=x)$ for $\law(X)$-almost every $x$.
These conditional laws have finite second moment and finite relative
entropy with respect to $\gamma_d$ almost surely.
Averaging the scaled Talagrand bound used in \eqref{eq:beta} with
$s=e^{-I_X(1/r)/d}$, we obtain
\[
 ds=\beta'(r)=\E Z^\top\widetilde Z
 \ge ds+s\big(I_X(1/r)-I(X;\widetilde Z)\big)\ge ds .
\]
The conditional inequalities must therefore be equalities almost surely.
For $\law(X)$-almost every $x$, the conditional law is
$\mathcal N(m_x,s^2I_d)$ for some $m_x$. Its unique optimal map from
$\gamma_d$ is $z\mapsto m_x+sz$. For one such $x$,
$S_r(x+rz)=m_x+sz$ for Lebesgue-almost every $z$, so $S_r$ is affine
almost everywhere with linear part $(s/r)I_d$. Since
$S_r(X+rZ)\sim\gamma_d$, Gaussian deconvolution shows that $X$ is
Gaussian with covariance $r^2(s^{-2}-1)I_d$.

Conversely, if $X\sim\mathcal N(m,\sigma^2I_d)$, then
$\beta(r)=d\sqrt{\sigma^2+r^2}$ and
$I_X(1/r)=(d/2)\log(1+\sigma^2/r^2)$ for $r>0$.
Thus \eqref{eq:beta-derivative} is an equality for every $r>0$,
and integration gives the asserted equality for all $r\ge0$.

\paragraph{Comparison of the integrals.}
The function $r(u)=1/u+u/(4a^2)$ for $0<u\le2a$ decreases
from $\infty$ to $1/a$, and
\[
 -r'(u)=\frac1{u^2}-\frac1{4a^2},\qquad
 \frac1{r(u)}=\frac{u}{1+u^2/(4a^2)}\le u.
\]
By monotonicity of $I_X$ in \eqref{eq:immse},
\[
 \begin{aligned}
 \int_{1/a}^\infty I_X(1/r)\dd r
 &=\int_0^{2a}I_X(1/r(u))(-r'(u))\dd u\\
 &\le\int_0^{2a}\left(1-\frac{u^2}{4a^2}\right)I_X(u)\frac{du}{u^2}\\
 &\le\int_0^{2a}\sqrt{1-\frac{u^2}{4a^2}}\,I_X(u)\frac{du}{u^2}
 =\frac\pi2\widetilde U_a(X),
 \end{aligned}
\]
where the last step uses \eqref{eq:limit} and $1-z\le\sqrt{1-z}$
on $[0,1]$.

We define $g_d(x)=x-d(1-e^{-x/d})$ for $x\ge0$ and $g_d(+\infty)=+\infty$.
By \eqref{eq:finite-deficits}, \eqref{eq:lower} and the integral comparison,
\[
 \begin{aligned}
 \Delta_a^+(X)
 &\ge\frac\pi2\widetilde U_a(X)-\big(\beta(1/a)-d/a\big)\\
 &\ge\int_{1/a}^\infty I_X(1/r)\dd r
       -d\int_{1/a}^\infty(1-e^{-I_X(1/r)/d})\dd r\\
 &=\int_{1/a}^\infty g_d(I_X(1/r))\dd r.
 \end{aligned}
\]
Similarly, by \eqref{eq:limiting-deficits}, \eqref{eq:lower} at $r=0$
and the integral identity in \eqref{eq:main},
\[
 \Delta_\infty^+(X)=M(X)-\beta(0)
 \ge\int_0^\infty g_d(I_X(1/r))\dd r.
\]
Since $g_d\ge0$, for $a\ge a_0>0$ both deficits dominate
\begin{equation}\label{eq:point}
 \int_{1/a_0}^\infty g_d(I_X(1/r))\dd r.
\end{equation}

\begin{proof}[Proof of Theorem~\ref{thm:limits}, point-mass limits]%
\pdfbookmark[3]{Proof of Theorem \ref*{thm:limits} (point-mass limits)}{result.masslimits}%
For the limiting deficits, we fix any $a_0>0$. For the entropic deficits,
we pass to a subsequence along which $a_n\ge a_0>0$.
We allow $I_X(1/r)=+\infty$. For $r>0$ and $Z$ independent of all inputs,
\[
 X_n\Rightarrow X\quad\Longrightarrow\quad
 (X_n,X_n+rZ)\Rightarrow(X,X+rZ).
\]
The lower semicontinuity of relative entropy implies
$I_X(1/r)\le\liminf_{n\to\infty}I_{X_n}(1/r)$.
Since $g_d$ is continuous and increasing on $[0,\infty]$, Fatou's lemma yields
\[
 \int_{1/a_0}^\infty g_d(I_X(1/r))\dd r
 \le\liminf_{n\to\infty}\int_{1/a_0}^\infty g_d(I_{X_n}(1/r))\dd r.
\]
By \eqref{eq:point}, either vanishing deficit forces the left side to
be zero.
Since $g_d(x)>0$ for $x>0$, we have $I_X(1/r)=0$ for some $r>0$.
Independence of $X$ and $X+rZ$ then gives
\[
 \mathcal N(X,r^2I_d)=\law(X+rZ\mid X)=\law(X+rZ)
 \quad\text{almost surely}.
\]
Equality of these Gaussian conditional laws for $\law(X)$-almost every input value
forces $X$ to be constant.
\end{proof}

\subsection{Equality cases and optimality of the constants}\label{sec:sharpness}

\begin{proof}[Conclusion of the proof of Theorem~\ref{thm:entropic}]
Proposition~\ref{prop:interpolation} establishes the left inequality in
\eqref{eq:finite} and its equality case. The right inequality follows
from \eqref{eq:point}, with equality only for a point mass by the
preceding proof. For a point mass both sides vanish.

For inputs supported on a line, translation and an orthogonal change
of coordinates reduce to $(X,0,\ldots,0)$ with scalar $X$.
The observation in the remaining coordinates is independent Gaussian
noise, so its mutual information with $X$ is zero and it does not
affect the conditional mean. For any coupling with
$Z=(Z_1,\ldots,Z_d)\sim\gamma_d$,
\[
 \E(X,0,\ldots,0)^\top Z=\E XZ_1,\qquad
 I(X;Z)\ge I(X;Z_1).
\]
Conversely, any scalar coupling can be extended by independent
Gaussian coordinates. Hence $G$, $M$, $\mathcal F_a$ and $U_a$
reduce to their scalar versions.

Let $\xi\sim\mathrm{Bernoulli}(p)$, $0<p<1$, and
$X_p=(\xi-p)/\sqrt{p(1-p)}$. The binary entropy is
$h_{\mathrm b}(p)=-p\log p-(1-p)\log(1-p)$, and
$\varphi,\Phi$ denote the standard normal density and distribution function,
respectively. For $Z\sim\gamma_1$, an optimal coupling is given by
\[
 \xi=\Ind_{\{Z>\Phi^{-1}(1-p)\}}.
\]
As in \cite[Appendix~D, p.~36]{kca}, after centering and rescaling, we obtain
\[
 \begin{aligned}
 G(X_p)
 &=\frac1{\sqrt{p(1-p)}}\int_{\Phi^{-1}(1-p)}^\infty z\varphi(z)\dd z\\
 &=\frac{\varphi(\Phi^{-1}(p))}{\sqrt{p(1-p)}}.
 \end{aligned}
\]
By the Gaussian tail asymptotics, as $p\downarrow0$,
\[
 \Phi^{-1}(1-p)\sim\sqrt{2\log(1/p)},\qquad
 \varphi(\Phi^{-1}(p))\sim p\sqrt{2\log(1/p)},\qquad
 h_{\mathrm b}(p)\sim p\log(1/p).
\]
Also, $\E X_p^2=1$, so \eqref{eq:immse} and \eqref{eq:mmse-bound}
imply $I_{X_p}(u)\le u^2/2$. Mutual information with a binary input
is bounded by its entropy. Consequently,
\begin{equation}\label{eq:twopoint}
 G(X_p)=\frac{\varphi(\Phi^{-1}(p))}{\sqrt{p(1-p)}}\sim\sqrt{2h_{\mathrm b}(p)},
 \quad p\downarrow0,\qquad
 I_{X_p}(u)\le\min\{u^2/2,h_{\mathrm b}(p)\}.
\end{equation}
Under this coupling, $X_p$ is a function of $Z$, so $I(X_p;Z)=h_{\mathrm b}(p)$.
Substitution into \eqref{eq:entropic-value} gives
\[
 \mathcal F_a(X_p)\ge aG(X_p)-h_{\mathrm b}(p).
\]
By \eqref{eq:immse} and \eqref{eq:twopoint},
\[
 \begin{aligned}
 M(X_p)&\le\int_0^\infty\min\{u^2/2,h_{\mathrm b}(p)\}\frac{du}{u^2}\\
 &=\frac12\int_0^{\sqrt{2h_{\mathrm b}(p)}}du
 +h_{\mathrm b}(p)\int_{\sqrt{2h_{\mathrm b}(p)}}^\infty\frac{du}{u^2}
 =\sqrt{2h_{\mathrm b}(p)}.
 \end{aligned}
\]
Combining these bounds with \eqref{eq:finite}--\eqref{eq:limit}, we obtain
\begin{equation}\label{eq:sharp-bounds}
 aG(X_p)-h_{\mathrm b}(p)\le\mathcal F_a(X_p)\le\tfrac\pi2 U_a(X_p)
 \le aM(X_p)\le a\sqrt{2h_{\mathrm b}(p)}.
\end{equation}
For $a\ge a_0>0$ and sufficiently small $p$,
\[
 \frac\pi2\frac{G(X_p)-h_{\mathrm b}(p)/a_0}{\sqrt{2h_{\mathrm b}(p)}}
 \le\frac{\mathcal F_a(X_p)}{U_a(X_p)}\le\frac\pi2.
\]
By \eqref{eq:twopoint} and $h_{\mathrm b}(p)=o(G(X_p))$, the ratio
converges to $\pi/2$ as $p\downarrow0$, uniformly in $a\ge a_0$.

For a sequence of finitely supported $Y_n$ converging in $L^2$ to
a nonconstant Gaussian $Y$, Lemma~\ref{lem:cont}(i),(iii) implies, for
each fixed $a>0$,
\[
 \mathcal F_a(Y_n)\to\mathcal F_a(Y)=U_a(Y)>0,\qquad
 U_a(Y_n)\to U_a(Y).
\]
Hence $\mathcal F_a(Y_n)/U_a(Y_n)\to1$ as $n\to\infty$.
\end{proof}

\section{Proofs of Theorem~\ref{thm:area} and Corollaries~\ref{cor:cx} and~\ref{cor:width}}\label{sec:proofs}
\begin{proof}[Proof of Theorem~\ref{thm:area}]%
\pdfbookmark[2]{Proof of Theorem \ref*{thm:area}}{proof.area}%
The integral identity in \eqref{eq:main} is the second identity in
\eqref{eq:immse-differential}. Dividing \eqref{eq:finite} by $a$, we have
\[
 \widetilde U_a(X)\le\frac{\mathcal F_a(X)}a\le\frac\pi2\widetilde U_a(X).
\]
Letting $a\to\infty$ and using \eqref{eq:limit}--\eqref{eq:entropic-limit},
we find
\[
 \frac2\pi M(X)\le G(X)\le M(X).
\]
By Theorem~\ref{thm:limits} with $X_n=X$, $\Delta_\infty^+(X)=0$
implies that $X$ is almost surely constant, and $\Delta_\infty^-(X)=0$
implies that $X$ is Gaussian.
The converses follow from \eqref{eq:gaussian-mmse}.

For the finitely supported inputs of Section~\ref{sec:sharpness},
\eqref{eq:twopoint} and \eqref{eq:sharp-bounds} give
\[
 1\le\frac{M(X_p)}{G(X_p)}
 \le\frac{\sqrt{2h_{\mathrm b}(p)}}{G(X_p)}\longrightarrow1,
 \qquad p\downarrow0.
\]
For finitely supported $Y_n$ converging in $L^2$ to a nonconstant
Gaussian $Y$, Lemma~\ref{lem:cont}(i),(iii) and \eqref{eq:gaussian-mmse}
yield
\[
 \frac{M(Y_n)}{G(Y_n)}\longrightarrow\frac{M(Y)}{G(Y)}=\frac\pi2,
 \qquad n\to\infty.
\]
\end{proof}

\begin{proof}[Proof of Corollary~\ref{cor:cx}]%
\pdfbookmark[2]{Proof of Corollary \ref*{cor:cx}}{proof.cx}%
By continuity in $\sigma$, \eqref{eq:sg} holds at $\sigma_X$.
If $\sigma_X=0$, then $X=0$ almost surely and \eqref{eq:cx} is immediate.
Otherwise $X/\sigma_X$ has variance proxy $1$.
For any coupling of $X$ and a random vector $Y$ with a finitely supported law,
applying the inequality of Khribch and Ch\'erief-Abdellatif~\cite[Theorem~2, (30)]{kca}
and then the upper bound in Theorem~\ref{thm:area}, we obtain
\[
 \E Y^\top X\le\sqrt2\,\sigma_X M(Y)
 \le\frac{\pi}{\sqrt2}\,\sigma_X G(Y).
\]
We first prove the comparison for finite maxima of affine functions
(cf.~\cite[Sections~1 and~6.1, proof of Theorem~1]{kca}).
Let $c=(\pi/\sqrt2)\sigma_X$ and
\[
 f(x)=\max_{t\in T}(t^\top x+b_t),
\]
where $T\subset\R^d$ is a nonempty finite set and $b_t\in\R$
for $t\in T$. We define $Y$ as the first maximizer for $f(X)$ in a fixed order
on $T$. Since $Y$ takes values in $T$, for every coupling with $Z\sim\gamma_d$,
\[
 \E(cY^\top Z+b_Y)\le\E\max_{t\in T}(ct^\top Z+b_t).
\]
Taking the supremum over these couplings, we obtain
\[
 \begin{aligned}
 \E f(X)&=\E(Y^\top X+b_Y)\le cG(Y)+\E b_Y\\
 &=\sup_{Z\sim\gamma_d}\E(cY^\top Z+b_Y)
 \le\E f(cZ).
 \end{aligned}
\]
We now consider a general finite-valued convex function $f$ on $\R^d$.
Let $(x_i)_{i\ge1}$ be a dense sequence in $\R^d$, and let $\ell_i$ be
a supporting affine function of $f$ at $x_i$. Then
\[
 f_j(x):=\max_{1\le i\le j}\ell_i(x)\uparrow f(x),
 \qquad j\to\infty,\quad x\in\R^d.
\]
Indeed, $\sup_{i\ge1}\ell_i$ is finite and convex, hence continuous,
and agrees with $f$ on a dense set. With $\ell=\ell_1$, we have
$\E\ell(X)=\E\ell(cZ)$ since $X$ and $cZ$ are centered, and
\[
 0\le f_j-\ell\uparrow f-\ell,\qquad j\to\infty,
\]
\[
 \E[f_j(X)-\ell(X)]\le\E[f_j(cZ)-\ell(cZ)].
\]
The monotone convergence theorem implies $\E f(X)\le\E f(cZ)$,
allowing infinite expectations. This proves \eqref{eq:convex-order}
for $X$ and $cZ$.

Applying \cite[Theorem~1.1]{lz} to each projection $\theta^\top X$
with $\|\theta\|=1$ and using \eqref{eq:orlicz}, we obtain $\sigma_X\le\sqrt{\log 2}\,\Kpsi(X)$.
For $c'=\pi\sqrt{\log 2/2}\,\Kpsi(X)$ we have $c'\ge c$. If $Z'$
is an independent copy of $Z$, then
\[
 cZ+\sqrt{(c')^2-c^2}\,Z'\sim\mathcal N(0,(c')^2 I_d),\qquad
 \E[cZ+\sqrt{(c')^2-c^2}\,Z'\mid Z]=cZ .
\]
The conditional form of Jensen's inequality implies $cZ\cx c'Z$,
proving the second bound in \eqref{eq:cx} by transitivity.
\end{proof}

\begin{proof}[Proof of Corollary~\ref{cor:width}]%
\pdfbookmark[2]{Proof of Corollary \ref*{cor:width}}{proof.width}%
By \eqref{eq:width-id}, for any $X$ supported on $T$ and any coupling
with $Z\sim\gamma_d$,
\[
 \E X^\top Z\le\E\max_{t\in T}t^\top Z=w(T).
\]
Equality holds when $X$ is the first maximizer of $t^\top Z$ in a fixed
order on $T$. Thus $G(X)=w(T)$ for that $X$.
For distinct $x,y\in T$,
\[
 \begin{aligned}
 w(T)&\ge\E\max\{x^\top Z,y^\top Z\}
 =\frac12\E|(x-y)^\top Z|=\frac{\|x-y\|}{\sqrt{2\pi}}>0.
 \end{aligned}
\]
The maximizing index is therefore nonconstant, and Theorem~\ref{thm:area}
implies
\[
 w(T)=G(X)<M(X)\le\sup_{Y:\,Y\in T\ \mathrm{a.s.}}M(Y).
\]
By Lemma~\ref{lem:cont}(i), $M$ is continuous on the compact probability
simplex on $T$, so a maximizing law exists. Let $X^\star$ have this law.
The strict lower bound implies that $X^\star$ is nonconstant; being
finitely supported, it is non-Gaussian. Hence Theorem~\ref{thm:area}
yields
\[
 \max_{X:\,X\in T\ \mathrm{a.s.}}M(X)=M(X^\star)
 <\frac\pi2 G(X^\star)\le\frac\pi2 w(T).
\]

\emph{Optimality of the lower constant.}
For $d\ge2$, let $T_d=\{e_1,\ldots,e_d\}$ be the standard basis of $\R^d$.
Every $Y$ supported on $T_d$ has second moment one and discrete entropy
at most $\log d$. By \eqref{eq:mmse-bound} and \eqref{eq:immse},
\[
 I_Y(u)\le\min\{u^2/2,\log d\},\qquad
 M_{T_d}\le\int_0^\infty\min\{u^2/2,\log d\}\,\frac{du}{u^2}
 =\sqrt{2\log d}.
\]
On the other hand, $w(T_d)=\E\max_{1\le i\le d}Z_i$ for $Z\sim\gamma_d$.
For $0<\eta<1$ and $r_d=(1-\eta)\sqrt{2\log d}$, the Gaussian tail
asymptotics imply $d(1-\Phi(r_d))\to\infty$. Hence
\[
 \Pp\left(\max_{1\le i\le d}Z_i\le r_d\right)
 =\Phi(r_d)^d\le e^{-d(1-\Phi(r_d))}\longrightarrow0,\quad d\to\infty.
\]
The negative part of the maximum is bounded by $|Z_1|$.
Consequently $w(T_d)\ge r_d(1-o(1))-\E|Z_1|$.
Since $\eta$ is arbitrary and $w(T_d)<M_{T_d}\le\sqrt{2\log d}$,
we obtain $M_{T_d}/w(T_d)\to1$.

\emph{Optimality of the upper constant.}
We couple a random vector $X_d$ uniformly distributed on the sphere
of radius $\sqrt d$
with $Z\sim\gamma_d$ by setting $X_d=\sqrt d\,Z/\|Z\|$ almost surely. Then
\[
 \E\|X_d-Z\|^2=\E(\sqrt d-\|Z\|)^2
 \le\frac1d\E(d-\|Z\|^2)^2=2.
\]
For $u>0$ and $Z'\sim\gamma_d$ independent of $Z$, the vectors $uX_d+Z'$ and
$uZ+Z'$ have the same second moment. Since the latter is Gaussian with
covariance $(1+u^2)I_d$, comparison of their entropies and the
data-processing inequality yield
\[
 \begin{aligned}
 0\le \frac d2\log(1+u^2)-I_{X_d}(u)
 &=\KL\big(\law(uX_d+Z')\Vert\law(uZ+Z')\big)\\
 &\le\E\KL\big(\mathcal N(uX_d,I_d)\Vert\mathcal N(uZ,I_d)\big)\\
 &=\frac{u^2}2\E\|X_d-Z\|^2\le u^2.
 \end{aligned}
\]
Here we apply the chain rule for relative entropy to the joint laws of
$(X_d,Z,uX_d+Z')$ and $(X_d,Z,uZ+Z')$ and project onto the last coordinate. By \eqref{eq:immse} and
the dominated convergence theorem,
\[
 \frac{M(X_d)}d
 =\int_0^\infty\frac{I_{X_d}(u)}{d}\,\frac{du}{u^2}
 \longrightarrow\int_0^\infty\frac{\log(1+u^2)}2\,\frac{du}{u^2}
 =\frac\pi2,\quad d\to\infty,
\]
where the limiting integrand dominates those on the left and the last
equality follows from \eqref{eq:immse}--\eqref{eq:gaussian-mmse}.
For fixed $d$, we choose a sequence of finite nets on the sphere with
mesh tending to zero. The nearest-point approximations to $X_d$ then
converge to $X_d$ in $L^2$. By Lemma~\ref{lem:cont}(i) and
\eqref{eq:limit}, we can choose a finite net $S_d$ with at least two
points and $M_{S_d}\ge M(X_d)-1$. Since
$w(S_d)\le\sqrt d\,\E\|Z\|\le d$,
\[
 \frac{M(X_d)-1}{d}\le\frac{M_{S_d}}d
 \le\frac{M_{S_d}}{w(S_d)}<\frac\pi2.
\]
This proves optimality of the upper constant.

\emph{Fixed dimension.}
Translation and rescaling leave $M_T/w(T)$ unchanged, so we may assume
that $0\in T$ and that $T$ has diameter one. Then $T$ lies in the closed
unit ball and $w(T)\ge1/\sqrt{2\pi}$ by the two-point bound above.
For the maximizers $X$ of $G$ and $X^\star$ of $M$ used at the start
of the proof,
\[
 \frac{M(X)}{G(X)}\le\frac{M_T}{w(T)}
 \le\frac{M(X^\star)}{G(X^\star)}.
\]
Both $M(X)$ and $M(X^\star)$ are at least $1/\sqrt{2\pi}$.
On the closed unit ball, weak convergence can be realized as $L^2$
convergence by the Skorokhod representation theorem and bounded
convergence. Thus $M$ and $G$ are weakly continuous there by
Lemma~\ref{lem:cont}(i),(iii) and \eqref{eq:limit}. The laws on the
ball with $M(Y)\ge1/\sqrt{2\pi}$ form a weakly compact set containing
neither point masses nor nonconstant Gaussian laws. By
Theorem~\ref{thm:area}, the continuous ratio $M/G$ has minimum greater
than $1$ and maximum less than $\pi/2$ on this set.
\end{proof}

\section{Information-constrained transport and rate distortion}\label{sec:rate}

In \eqref{eq:entropic-value} we penalize the mutual information of a
coupling. Following Liu~\cite[(3)]{liurd}, we now impose the constraint
$I(X;Z)\le R$ in \eqref{eq:MB}. For a square-integrable $X$ in $\R^d$
and $R\ge0$, we compare the resulting maximal Gaussian correlation
$C_X(R)$ with the integral $J_X(R)$ obtained by replacing $I_X(u)$
with $\min\{R,I_X(u)\}$ in \eqref{eq:immse}.
\[
 C_X(R):=\sup_{\substack{Z\sim\gamma_d\\ I(X;Z)\le R}}\E X^\top Z,
 \qquad J_X(R):=\int_0^\infty\min\{R,I_X(u)\}\,\frac{du}{u^2}.
\]
Expanding the squared distance in the definition of the
information-constrained Wasserstein divergence of Bai, Wu and
\"Ozg\"ur~\cite[Definition~2.2]{bwo}, we obtain
\[
 \inf_{\substack{Z\sim\gamma_d\\ I(X;Z)\le R}}\E\|X-Z\|^2
 =\E\|X\|^2+d-2C_X(R).
\]
For absolutely continuous inputs, their lower bound on $C_X(R)$
in terms of differential entropy~\cite[Theorem~2.2]{bwo} is attained for Gaussian laws with covariance $\sigma^2I_d$, $\sigma>0$.
The comparisons below also apply to discrete and singular inputs.

\begin{theorem}[Gaussian correlation under a mutual information constraint]\label{thm:budget}%
\pdfbookmark[2]{Theorem \ref*{thm:budget} (Gaussian correlation under a mutual information constraint)}{result.budget}%
For every square-integrable $X$ and $R\ge0$,
\begin{equation}\label{eq:budget}
 \frac2\pi J_X(2R)\le C_X(R)\le J_X(R).
\end{equation}
Both inequalities are strict for nonconstant $X$ and $0<R<\infty$.
In particular, for every $a>0$,
\[
 C_X\big(I_X(a)\big)\le\int_0^a m_X(u)\dd u
 \le\frac\pi2 C_X\big(I_X(a)/2\big).
\]
Both dimension-free constants in \eqref{eq:budget} are optimal for
each $R>0$. With these constants, replacing $2R$ on the
left by $kR$ with $k>2$, or $R$ on the right by $kR$ with $0<k<1$,
fails for some $R>0$ even in dimension one.
\end{theorem}

\begin{proof}[Proof of Theorem~\ref{thm:budget}]%
\pdfbookmark[2]{Proof of Theorem \ref*{thm:budget}}{proof.budget}%
For $b>0$, we first compare the penalized value with the integral
over $0<u<b$,
\[
 Q_X(b):=\int_0^b I_X(u)\,\frac{du}{u^2}.
\]
We claim that for every $a>0$,
\begin{equation}\label{eq:rd-entropic}
 \frac2\pi Q_X(4a/\pi)\le\widetilde U_a(X)
 \le\frac{\mathcal F_a(X)}a\le Q_X(a).
\end{equation}
The middle inequality is the lower bound in \eqref{eq:finite}.
For the last inequality, we use \eqref{eq:lower} and substitute $u=1/t$
to obtain
\[
 \frac{\mathcal F_a(X)}a
 \le d\int_0^a\big(1-e^{-I_X(u)/d}\big)\,\frac{du}{u^2}
 \le Q_X(a).
\]
For the first inequality, we rewrite \eqref{eq:limit} as
\[
 \frac\pi2\widetilde U_a(X)=\int_0^\infty k_a(u)I_X(u)\,\frac{du}{u^2},
 \qquad k_a(u)=\sqrt{\max\{1-u^2/(4a^2),0\}}.
\]
Since $1-k_a(u)=O(u^2)$ as $u\downarrow0$, integration by parts yields
\[
 \int_0^\infty\frac{1-k_a(u)}{u^2}\dd u
 =\frac1{4a^2}\int_0^{2a}\frac{du}{\sqrt{1-u^2/(4a^2)}}=\frac\pi{4a}.
\]
The function $k_a(u)-\Ind_{\{u<b\}}$ is nonpositive for $u<b$ and
nonnegative for $u>b$. Its product with $I_X(u)-I_X(b)$ is therefore
nonnegative by \eqref{eq:immse}. Consequently
\[
 \begin{aligned}
 \frac\pi2\widetilde U_a(X)-Q_X(b)
 &=\int_0^\infty\big(k_a(u)-\Ind_{\{u<b\}}\big)I_X(u)\,\frac{du}{u^2}\\
 &\ge I_X(b)\left(\frac1b-\frac{\pi}{4a}\right).
 \end{aligned}
\]
The choice $b=4a/\pi$ proves \eqref{eq:rd-entropic}.
If $X$ is nonconstant, the positive Gaussian likelihood makes the
conditional law of $X$ given $Y_u$ equivalent to $\law(X)$ at every
finite $u$. Hence $m_X(u)>0$ and $I_X$ is strictly increasing.
The product above is then strictly positive on $(0,b)$, so the first
inequality in \eqref{eq:rd-entropic} is strict for every $a>0$.

\emph{Passage to the constrained problem.}
By \eqref{eq:entropic-value} (cf.~\cite[(4)]{liurd}),
\[
 \frac{\mathcal F_a(X)}a
 =\sup_{S\ge0}\big\{C_X(S)-S/a\big\}.
\]
For any coupling with finite mutual information, we may choose
$S=I(X;Z)$. Conversely, $I(X;Z)/a\le S/a$ for every coupling
feasible at $S$. In particular,
$\sup_{S\ge0}C_X(S)=G(X)$ by \eqref{eq:entropic-limit}.

For $R>0$, we can recover $C_X(R)$ from the penalized values by
\[
 C_X(R)=\inf_{a>0}\left\{\frac{\mathcal F_a(X)}a+\frac Ra\right\}.
\]
The preceding supremum formula implies the upper bound on $C_X(R)$.
For the reverse inequality, mixing couplings preserves both marginals,
so convexity of relative entropy in the joint law implies concavity
of $C_X$. Since $C_X$ is finite and nondecreasing, at $R>0$ it has
a supporting line of slope $\lambda\ge0$. Thus
\[
 C_X(S)-\lambda S\le C_X(R)-\lambda R,\qquad S\ge0.
\]
If $\lambda>0$, the infimum is attained at $a=1/\lambda$.
For $\lambda=0$, we have $C_X(R)=\sup_{S\ge0}C_X(S)=G(X)$ and
\eqref{eq:entropic-limit} gives equality in the limit $a\to\infty$.

Splitting the integral at any $b>0$, we find
$J_X(S)\le Q_X(b)+S/b$, with equality if $S=I_X(b)$.
By continuity and monotonicity of $I_X$, this covers
$0<S<\sup_{u>0}I_X(u)$. For $S=0$ and $S\ge\sup_{u>0}I_X(u)$
we obtain equality in the limits $b\downarrow0$ and $b\to\infty$,
respectively, by \eqref{eq:immse}. Thus
\[
 J_X(S)=\inf_{b>0}\{Q_X(b)+S/b\},\qquad S\ge0.
\]
Applying the two infimum formulas to \eqref{eq:rd-entropic}, with
$b=4a/\pi$ in the lower bound, we obtain
\[
 \begin{aligned}
 C_X(R)&\ge\inf_{a>0}\left\{\frac2\pi Q_X(4a/\pi)+\frac Ra\right\}
 =\frac2\pi\inf_{b>0}\left\{Q_X(b)+\frac{2R}b\right\}
 =\frac2\pi J_X(2R),\\
 C_X(R)&\le\inf_{a>0}\left\{Q_X(a)+\frac Ra\right\}=J_X(R).
 \end{aligned}
\]
At $R=0$, independence gives $C_X(0)=0=J_X(0)$. As $R\to\infty$,
$C_X(R)\uparrow G(X)$ and $J_X(R)\uparrow M(X)$, recovering
\eqref{eq:main}.

For $a>0$, \eqref{eq:immse} and Tonelli's theorem imply
\[
 Q_X(a)=\int_0^a v m_X(v)\left(\frac1v-\frac1a\right)\dd v,\qquad
 J_X(I_X(a))=Q_X(a)+\frac{I_X(a)}a=\int_0^a m_X(v)\dd v.
\]
The finite-interval bounds follow by applying \eqref{eq:budget} at
$R=I_X(a)$ and $R=I_X(a)/2$.

We prove strictness in \eqref{eq:budget} together with the equality
cases in Proposition~\ref{prop:refined-budget} below.

\emph{Optimality of the factors multiplying $R$ in \eqref{eq:budget}.}
For $X\sim\gamma_1$, a coupling with correlation $\rho$ has mutual
information at least $-\tfrac12\log(1-\rho^2)$, with equality for a
jointly Gaussian pair, as in the proof of Lemma~\ref{lem:gaussian}.
The resulting formula for $C_X(R)$ is the scalar case
of~\cite[Theorem~2.2 and Appendix~B]{bwo}.
Since $I_X(a)=\tfrac12\log(1+a^2)$ and $m_X(u)=1/(1+u^2)$,
\[
 C_X(R)=\sqrt{1-e^{-2R}},\qquad
 J_X(R)=\arctan\sqrt{e^{2R}-1}=\arccos(e^{-R}).
\]
For $k>0$,
\[
 \begin{aligned}
 C_X(R)&\sim\sqrt{2R},& J_X(kR)&\sim\sqrt{2kR}, &&R\downarrow0,\\
 1-C_X(R)&\sim\tfrac12 e^{-2R},&
 1-\tfrac2\pi J_X(kR)&\sim\tfrac2\pi e^{-kR}, &&R\to\infty.
 \end{aligned}
\]
The first line rules out $k<1$ in the upper bound and the second
rules out $k>2$ in the lower bound.

\emph{Optimality at fixed $R>0$.}
For the standardized Bernoulli variable $X_p$ in \eqref{eq:twopoint},
the entropy $h_{\mathrm b}(p)$ is less than $R$ for all sufficiently
small $p$. Every coupling is then feasible, and
$I_{X_p}(u)\le h_{\mathrm b}(p)<R$ for every $u\ge0$. By \eqref{eq:twopoint} and \eqref{eq:sharp-bounds},
\[
 \frac{C_{X_p}(R)}{J_{X_p}(R)}=\frac{G(X_p)}{M(X_p)}
 \longrightarrow1,\quad p\downarrow0.
\]

For the lower bound, in dimension $d\ge2$ we consider
\[
 X^{(d)}=B_dU_d,\qquad U_d\sim\gamma_d,\qquad
 B_d\sim\mathrm{Bernoulli}(p_d),\qquad p_d=d^{-2},
\]
where $B_d$ and $U_d$ are independent.
Since $B_d=\Ind_{\{X^{(d)}\ne0\}}$ almost surely, the chain rule for
the Gaussian channel \eqref{eq:channel} with input $X^{(d)}$ gives
\[
 I_{X^{(d)}}(u)=I(B_d;Y_u)+I(X^{(d)};Y_u\mid B_d)
 \ge\frac{p_dd}2\log(1+u^2).
\]
By the scalar Gaussian formula above,
\[
 J_{X^{(d)}}(2R)\ge p_dd\,\arccos\big(e^{-2R/(p_dd)}\big)
 \sim\frac\pi2 p_dd,\quad d\to\infty.
\]
For any coupling of $X^{(d)}$ and $Z\sim\gamma_d$, Jensen's inequality gives,
for $0<t<1/2$,
\[
 \E[\|Z\|^2\mid B_d=1]\le\frac1t\log\frac{\E e^{t\|Z\|^2}}{p_d}
 =\frac{-\tfrac d2\log(1-2t)+\log(1/p_d)}t.
\]
With $t=d^{-1/2}$ and $d>4$, the right side is
$d+O(\sqrt d\log d)=d+o(d)$, uniformly over the couplings.
Since $X^{(d)}$ has conditional law $\gamma_d$ given $B_d=1$,
the conditional Cauchy--Schwarz inequality yields
\[
 \E (X^{(d)})^\top Z
 \le p_d\sqrt{d\,\E[\|Z\|^2\mid B_d=1]}\le p_dd(1+o(1)).
\]
Taking the supremum and using \eqref{eq:budget}, we conclude that
\[
 \frac{C_{X^{(d)}}(R)}{J_{X^{(d)}}(2R)}\longrightarrow\frac2\pi,
 \quad d\to\infty.
\]
\end{proof}

\paragraph{Refined bounds and equality cases.}
We retain the full weight in $\widetilde U_a$ for the lower bound and
the exponential in \eqref{eq:lower} for the upper bound. For $R\ge0$,
we define
\[
 L_X(R):=\inf_{a>0}\frac{U_a(X)+R}{a},\qquad
 B_X(R):=d\int_0^\infty
 \left(1-e^{-\min\{R,I_X(u)\}/d}\right)\frac{du}{u^2}.
\]

\begin{proposition}[Refined bounds under a mutual information constraint]\label{prop:refined-budget}%
\pdfbookmark[2]{Proposition \ref*{prop:refined-budget} (Refined bounds under a mutual information constraint)}{result.refinedbudget}%
For every square-integrable $X$ in $\R^d$ and $R\ge0$,
\begin{equation}\label{eq:refined-budget}
 \frac2\pi J_X(2R)\le L_X(R)\le C_X(R)\le B_X(R)\le J_X(R).
\end{equation}
For $0<R<\infty$, the equality cases are
\[
 \begin{aligned}
 \tfrac2\pi J_X(2R)=L_X(R)
    &\quad\Longleftrightarrow\quad 2R\ge\sup_{u>0}I_X(u),\\
 L_X(R)=C_X(R)
    &\quad\Longleftrightarrow\quad X\text{ is Gaussian, possibly singular},\\
 C_X(R)=B_X(R)
    &\quad\Longleftrightarrow\quad X\sim\mathcal N(m,\sigma^2I_d)
                    \text{ for some }m\in\R^d,\ \sigma\ge0,\\
 B_X(R)=J_X(R)
    &\quad\Longleftrightarrow\quad X\text{ is constant}.
 \end{aligned}
\]
For every $a>0$,
\[
 C_X(I_X(a))\le B_X(I_X(a))
 =\int_0^a e^{-I_X(u)/d}m_X(u)\dd u
 \le\int_0^a m_X(u)\dd u.
\]
\end{proposition}

\begin{proof}[Proof of Proposition~\ref{prop:refined-budget}]%
\pdfbookmark[2]{Proof of Proposition \ref*{prop:refined-budget}}{proof.refinedbudget}%
At $R=0$ all five quantities vanish, since $U_a(X)=O(a^2)$ as
$a\downarrow0$. We assume $0<R<\infty$.

\emph{Lower bounds.}
Adding $R/a$ to the first three terms of \eqref{eq:rd-entropic} and
taking infima as in the proof of Theorem~\ref{thm:budget} gives
\[
 \frac2\pi J_X(2R)\le L_X(R)\le
 \inf_{a>0}\frac{\mathcal F_a(X)+R}{a}=C_X(R).
\]
Both objectives are continuous for $a>0$, the first by dominated
convergence in \eqref{eq:limit} with majorant $2I_X(u)/(\pi u^2)$
and the second by convexity of $\mathcal F_a(X)$ in $a$.
They tend to infinity at zero
and have limits $(2/\pi)M(X)$ and $G(X)$, respectively, at infinity.
Thus each attains its minimum if we allow $a=\infty$ with these values.

If $2R\ge\sup_{u>0}I_X(u)$, then $J_X(2R)=M(X)$, so
$L_X(R)=(2/\pi)J_X(2R)$ by taking $a=\infty$. Otherwise
$J_X(2R)<M(X)$ by continuity of $I_X$. At a finite minimizer for
$L_X(R)$ the first inequality in \eqref{eq:rd-entropic} is strict,
and at infinity the value $(2/\pi)M(X)$ is strictly larger than
$(2/\pi)J_X(2R)$. This proves the first equivalence.

For Gaussian $X$, $U_a(X)=\mathcal F_a(X)$ for every $a>0$ by
Lemma~\ref{lem:gaussian}, so $L_X(R)=C_X(R)$. For non-Gaussian $X$,
the objective defining $L_X(R)$ is strictly smaller at any minimizer
for $C_X(R)$, by Theorem~\ref{thm:entropic} at finite $a$ and
Theorem~\ref{thm:area} at infinity. Hence $L_X(R)<C_X(R)$.

\emph{Upper bounds.}
For every coupling of $X$ and $\widetilde Z\sim\gamma_d$ with
$I(X;\widetilde Z)\le R$, \eqref{eq:beta}
bounds $\E X^\top\widetilde Z$ from above. Taking the supremum and
using \eqref{eq:lower}, we obtain for $r>0$
\[
 \begin{aligned}
 C_X(R)&\le\beta(r)-rd e^{-R/d}\\
 &\le rd(1-e^{-R/d})+
       d\int_r^\infty\big(1-e^{-I_X(1/t)/d}\big)\dd t .
 \end{aligned}
\]
If $R<\sup_{u>0}I_X(u)$, we choose $r$ with $I_X(1/r)=R$.
By monotonicity of $I_X$, the substitution $u=1/t$ identifies the
last expression with $B_X(R)$. Otherwise we let $r\downarrow0$ and
use the extension of \eqref{eq:lower} to zero. In both cases,
$C_X(R)=B_X(R)$ requires equality in the second bound of
\eqref{eq:lower}. By Section~\ref{sec:reverse}, this forces
$X\sim\mathcal N(m,\sigma^2I_d)$ for some $\sigma\ge0$.
The last inequality in \eqref{eq:refined-budget} follows from
$d(1-e^{-v/d})\le v$ for $v\ge0$, with strict inequality for $v>0$.
Thus it is strict exactly when $X$ is nonconstant.

At $R=I_X(a)$ we split the integral at $a$. Integration by parts,
using $I_X(u)=O(u^2)$ at zero and \eqref{eq:immse-differential}, gives
\[
 \begin{aligned}
 B_X(I_X(a))
 &= d\int_0^a\big(1-e^{-I_X(u)/d}\big)\frac{du}{u^2}
       +\frac da\big(1-e^{-I_X(a)/d}\big)\\
 &=\int_0^a e^{-I_X(u)/d}m_X(u)\dd u
 \le\int_0^a m_X(u)\dd u .
 \end{aligned}
\]
For $X\sim\mathcal N(m,\sigma^2I_d)$ with $\sigma>0$, these budgets
range over $(0,\infty)$. By \eqref{eq:gaussian-mmse},
\[
 B_X(R)=d\int_0^a\frac{\sigma^2\dd u}{(1+\sigma^2u^2)^{3/2}}
 =\frac{d\sigma^2a}{\sqrt{1+\sigma^2a^2}}
 =d\sigma\sqrt{1-e^{-2R/d}}.
\]
A jointly Gaussian coupling with
$\Cov(X,\widetilde Z)=\sigma\sqrt{1-e^{-2R/d}}\,I_d$
has mutual information $R$ and attains this value. For $\sigma=0$
both quantities vanish.

Finally, equality on the left in \eqref{eq:budget} requires a Gaussian
input with $\sup_{u>0}I_X(u)\le2R$. Every nonconstant Gaussian input
has unbounded $I_X$ by \eqref{eq:gaussian-mmse} and \eqref{eq:immse}.
Equality on the right requires $B_X(R)=J_X(R)$. This completes the
proof of strictness in Theorem~\ref{thm:budget}.
\end{proof}

\paragraph{Comparison with the entropy bound.}
For $X$ with a density and finite differential entropy, we set
$\sigma_h=\exp((h(X)-h(\gamma_d))/d)$ and
$Y\sim\mathcal N(0,\sigma_h^2 I_d)$. The entropy power
inequality~\cite[Theorem~4, (10)]{dct} applied to $uX$ and independent
$Z\sim\gamma_d$ yields
\[
 I_X(u)=h(uX+Z)-h(Z)
 \ge\frac d2\log(1+\sigma_h^2u^2)=I_Y(u),\qquad u>0.
\]
Hence $U_a(X)\ge U_a(Y)$ for every $a>0$. By
Proposition~\ref{prop:refined-budget},
\[
 C_X(R)\ge L_X(R)\ge L_Y(R)=C_Y(R)
 =d\sigma_h\sqrt{1-e^{-2R/d}}.
\]
This recovers the bound of Bai, Wu and
\"Ozg\"ur~\cite[Theorem~2.2, (15)]{bwo}. When $h(X)=-\infty$,
their bound reduces to $C_X(R)\ge0$.

\paragraph{Comparison with the rate-distortion integral.}
For square-integrable $X$, Shannon's rate-distortion function~\cite{shannon} is
\[
 R_X(s^2)=\inf_{Y:\,\E\|X-Y\|^2\le s^2}I(X;Y),\qquad s\ge0,
\]
where the infimum is over all joint laws of $(X,Y)$ on $\R^d\times\R^d$
with first marginal $\law(X)$. The reproduction law $\law(Y)$ is
unrestricted. For $R\ge0$, we write
\[
 A_X(R):=\int_0^\infty\sqrt{\min\{R,R_X(s^2)\}}\dd s.
\]
Liu~\cite[Theorem~1, (3) and (12)--(18)]{liurd} established
$C_X(R)\asymp A_X(R)$. Theorem~\ref{thm:budget} allows us to give
explicit constants and to determine the best constant in the upper bound.

\begin{corollary}[Rate-distortion bounds for Gaussian correlation]\label{cor:rd}%
\pdfbookmark[2]{Corollary \ref*{cor:rd} (Rate-distortion bounds for Gaussian correlation)}{result.rd}%
For every square-integrable $X$ and $R\ge0$,
\begin{equation}\label{eq:rd-comparison}
 \frac{2\sqrt2}{\pi}A_X(2R)\le C_X(R)\le2\sqrt2\,A_X(R).
\end{equation}
The dimension-free upper constant is optimal for each $R>0$.
\end{corollary}

\begin{proof}[Proof of Corollary~\ref{cor:rd}]%
\pdfbookmark[2]{Proof of Corollary \ref*{cor:rd}}{proof.rd}%
We adapt the argument of Liu~\cite[proof of Lemma~5]{liulift} to
compare the level sets of $I_X$ and $R_X$. For $s,u>0$, we claim that
\[
 I_X(u)>u^2s^2\quad\Longrightarrow\quad
 2R_X(s^2)>u^2s^2\quad\Longrightarrow\quad 2I_X(u)>u^2s^2.
\]
For each admissible $Y$, we use $Z\sim\gamma_d$ independent of $(X,Y)$.
The chain rule for mutual information and comparison with the conditional
Gaussian reference measure $\mathcal N(uY,I_d)$ give
\[
 \begin{aligned}
 I_X(u)&\le I(X;Y)+I(X;uX+Z\mid Y)\\
 &\le I(X;Y)+\E\KL(\mathcal N(uX,I_d)\Vert\mathcal N(uY,I_d))\\
 &=I(X;Y)+\frac{u^2}2\E\|X-Y\|^2.
 \end{aligned}
\]
Taking the infimum over all admissible $Y$, we obtain
\[
 I_X(u)\le R_X(s^2)+\frac{u^2s^2}2,\qquad
 I_X(u)>u^2s^2\ \Longrightarrow\ 2R_X(s^2)>u^2s^2.
\]
For the other implication, we use the conditional mean in
\eqref{eq:mmse} as the reproduction vector. By the data-processing inequality
and \eqref{eq:immse}, using that $m_X$ is nonincreasing,
\[
 \begin{aligned}
 R_X(m_X(u))&\le I(X;\E[X\mid uX+Z])\le I_X(u),\\
 u^2m_X(u)&\le 2\int_0^u v m_X(v)\dd v=2I_X(u).
 \end{aligned}
\]
Consequently,
\[
 2I_X(u)\le u^2s^2
 \quad\Longrightarrow\quad m_X(u)\le s^2
 \quad\Longrightarrow\quad R_X(s^2)\le I_X(u)\le u^2s^2/2.
\]
Taking the contrapositive proves the second implication.

We integrate the indicators of the three inequalities against $s\dd s\dd u$
on $\{s,u>0:us<\sqrt{2R}\}$. For $u>0$,
\[
 \begin{aligned}
 \int_0^{\sqrt{2R}/u}s\Ind_{\{I_X(u)>u^2s^2\}}\dd s
 &=\frac{\min\{2R,I_X(u)\}}{2u^2},\\
 \int_0^{\sqrt{2R}/u}s\Ind_{\{2I_X(u)>u^2s^2\}}\dd s
 &=\frac{\min\{R,I_X(u)\}}{u^2}.
 \end{aligned}
\]
For $s>0$, integration in $u$ gives
\[
 \int_0^{\sqrt{2R}/s}s\Ind_{\{2R_X(s^2)>u^2s^2\}}\dd u
 =\sqrt{2\min\{R,R_X(s^2)\}}.
\]
Tonelli's theorem now gives
\[
 \tfrac12 J_X(2R)\le\sqrt2\,A_X(R)\le J_X(R).
\]
Consequently, by \eqref{eq:budget} and monotonicity of $J_X$,
\[
 \frac{2\sqrt2}{\pi}A_X(2R)\le\frac2\pi J_X(2R)
 \le C_X(R)\le J_X(R)\le 2\sqrt2\,A_X(R).
\]
This proves \eqref{eq:rd-comparison}.

\emph{Optimality of the upper constant.}
For fixed $R>0$ we choose $\lambda>0$ so small that the numbers
$h_i=\lambda^2/[2(i+1)^2]$, $i\ge1$, satisfy $h_1<\log 2$ and
$\sum_{i=1}^\infty h_i<R$.
For each $i\ge1$, let $p_i\in(0,1/2)$ satisfy $h_{\mathrm b}(p_i)=h_i$.
The vector $X^{(m)}=(X_1,\ldots,X_m)$ has independent coordinates
with $X_i$ distributed as the standardized Bernoulli variable $X_{p_i}$
in \eqref{eq:twopoint}. Its entropy is less than $R$, so every
coupling of $X^{(m)}$ with $Z\sim\gamma_m$ satisfies the information
constraint. Independent optimal scalar couplings
attain the sum of the coordinatewise upper bounds. Since
$G(X_i)\sim\sqrt{2h_i}=\lambda/(i+1)$ as $i\to\infty$ by
\eqref{eq:twopoint}, we obtain
\[
 C_{X^{(m)}}(R)=G(X^{(m)})=\sum_{i=1}^m G(X_i)
 \sim\lambda\log m,\quad m\to\infty.
\]

For $1\le j\le m$ and distortion $z\in[j-1,j]$, let $B$ be a Bernoulli
variable independent of $X^{(m)}$ with $\Pp(B=1)=j-z$. We use the
reproduction vector $Y=(Y_1,\ldots,Y_m)$ given by
\[
 Y_i=
 \begin{cases}
  0,&1\le i<j,\\
  BX_j,&i=j,\\
  X_i,&j<i\le m.
 \end{cases}
\]
Each $X_i$ has second moment one, so
$\E\|X^{(m)}-Y\|^2=j-1+\Pp(B=0)=z$. Conditioning on $B$ and using
independence of the coordinates, we obtain
\[
 \begin{aligned}
 R_{X^{(m)}}(z)&\le I(X^{(m)};Y,B)=I(X^{(m)};Y\mid B)\\
 &=(j-z)h_j+\sum_{i=j+1}^m h_i
 \le\frac{\lambda^2}2\int_z^m\frac{dv}{(1+v)^2}.
 \end{aligned}
\]
The last bound uses the value of the decreasing integrand at the right
endpoint of each interval. For $z\ge m$, choosing $Y=0$
gives $R_{X^{(m)}}(z)=0$.
It follows that
\[
 A_{X^{(m)}}(R)
 \le\frac{\lambda}{\sqrt2}\int_0^{\sqrt m}\frac{ds}{\sqrt{1+s^2}}
 =\frac{\lambda}{\sqrt2}\log\big(\sqrt m+\sqrt{1+m}\big)
 \sim\frac{\lambda}{2\sqrt2}\log m,\quad m\to\infty.
\]
Together with \eqref{eq:rd-comparison}, these estimates show that
$C_{X^{(m)}}(R)/A_{X^{(m)}}(R)\to2\sqrt2$ as $m\to\infty$.
\end{proof}

\paragraph*{Acknowledgement of AI use:} The author discussed with AI models the research problems studied in the paper. The author used AI tools for LaTeX formatting, exposition, organization, literature search, and for language editing. The author reviewed and revised the manuscript, and takes full responsibility for its content.

\setlength{\bibsep}{4pt plus .5pt minus .5pt}


\begin{thebibliography}{99}
\small
\raggedright
\interlinepenalty=10000

\bibitem{bwo}
Bai, Y., Wu, X. and \"Ozg\"ur, A. (2023).
Information constrained optimal transport: From Talagrand, to Marton, to Cover.
\emph{IEEE Trans. Inform. Theory} \textbf{69} 2059--2073.
\href{https://doi.org/10.1109/TIT.2023.3237073}{doi:10.1109/\allowbreak TIT.2023.3237073}.
\arx{2008.10249}.

\bibitem{blm}
Boucheron, S., Lugosi, G. and Massart, P. (2013).
\emph{Concentration Inequalities: A Nonasymptotic Theory of Independence}.
Oxford Univ. Press, Oxford.
\href{https://doi.org/10.1093/acprof:oso/9780199535255.001.0001}{doi:10.1093/\allowbreak acprof:oso/\allowbreak 9780199535255.001.0001}.

\bibitem{brenier}
Brenier, Y. (1991).
Polar factorization and monotone rearrangement of vector-valued functions.
\emph{Comm. Pure Appl. Math.} \textbf{44} 375--417.
\href{https://doi.org/10.1002/cpa.3160440402}{doi:10.1002/\allowbreak cpa.3160440402}.

\bibitem{dp}
Davis, D. and Power, S. (2026).
The sharp one-dimensional convex sub-Gaussian comparison constant.
Preprint, \arx{2604.03170}.

\bibitem{dct}
Dembo, A., Cover, T.~M. and Thomas, J.~A. (1991).
Information theoretic inequalities.
\emph{IEEE Trans. Inform. Theory} \textbf{37} 1501--1518.
\href{https://doi.org/10.1109/18.104312}{doi:10.1109/18.104312}.

\bibitem{eks}
Erbar, M., Kuwada, K. and Sturm, K.-T. (2015).
On the equivalence of the entropic curvature-dimension condition
and Bochner's inequality on metric measure spaces.
\emph{Invent. Math.} \textbf{201} 993--1071.
\href{https://doi.org/10.1007/s00222-014-0563-7}{doi:10.1007/s00222-014-0563-7}.
\arx{1303.4382}.

\bibitem{fern76}
Fernique, X. (1976).
\'Evaluations de processus gaussiens compos\'es.
In \emph{Probability in Banach Spaces} (Oberwolfach, 1975).
\emph{Lecture Notes in Math.} \textbf{526} 67--83. Springer, Berlin.
\href{https://doi.org/10.1007/BFb0082342}{doi:10.1007/BFb0082342}.

\bibitem{fern81}
Fernique, X. (1981).
\'Evaluations de certaines fonctionnelles associ\'ees \`a des fonctions al\'eatoires gaussiennes.
\emph{Probab. Math. Statist.} \textbf{2} 1--29.

\bibitem{gsv}
Guo, D., Shamai, S. and Verd\'u, S. (2005).
Mutual information and minimum mean-square error in Gaussian channels.
\emph{IEEE Trans. Inform. Theory} \textbf{51} 1261--1282.
\href{https://doi.org/10.1109/TIT.2005.844072}{doi:10.1109/\allowbreak TIT.2005.844072}.
\arx{cs/0412108}.

\bibitem{janati}
Janati, H., Muzellec, B., Peyr\'e, G. and Cuturi, M. (2020).
Entropic optimal transport between unbalanced Gaussian measures
has a closed form. \emph{Adv. Neural Inform. Process. Syst.} \textbf{33} 10468--10479.
\arx{2006.02572}.

\bibitem{kca}
Khribch, E.~M. and Ch\'erief-Abdellatif, B.-E. (2026).
Information, estimation and the sub-Gaussian comparison theorem.
Preprint, \arx{2612.31552v1}.

\bibitem{lz}
Leskel\"a, L. and Zhukov, M. (2026).
Sharp constants relating the sub-Gaussian norm and the sub-Gaussian parameter.
\emph{Electron. Commun. Probab.} \textbf{31}, paper no.~13, 1--11.
\href{https://doi.org/10.1214/26-ECP761}{doi:10.1214/26-ECP761}.

\bibitem{liusoft}
Liu, J. (2023).
From soft-minoration to information-constrained optimal transport and spiked tensor models.
In \emph{2023 IEEE International Symposium on Information Theory (ISIT)}
666--671. IEEE. \arx{2305.08063}.
\href{https://doi.org/10.1109/ISIT54713.2023.10206594}{doi:10.1109/\allowbreak ISIT54713.2023.10206594}.

\bibitem{liulift}
Liu, J. (2025).
Simple and sharp generalization bounds via lifting.
\emph{Ann. Appl. Probab.}, to appear. \arx{2508.18682v5}.

\bibitem{liurd}
Liu, J. (2026).
Two-sided bounds for entropic optimal transport via a rate-distortion integral.
In \emph{2026 IEEE International Symposium on Information Theory (ISIT)}
1--6. IEEE. \arx{2604.14061v1}.
\href{https://doi.org/10.1109/ISIT62367.2026.11653611}{doi:10.1109/\allowbreak ISIT62367.2026.11653611}.

\bibitem{mp}
Marchenko, V.~A. and Pastur, L.~A. (1967).
Distribution of eigenvalues for some sets of random matrices.
\emph{Math. USSR-Sb.} \textbf{1} 457--483.
\href{https://doi.org/10.1070/SM1967v001n04ABEH001994}{doi:10.1070/\allowbreak SM1967v001n04ABEH001994}.

\bibitem{mccann}
McCann, R.~J. (1995).
Existence and uniqueness of monotone measure-preserving maps.
\emph{Duke Math. J.} \textbf{80} 309--323.
\href{https://doi.org/10.1215/S0012-7094-95-08013-2}{doi:10.1215/\allowbreak S0012-7094-95-08013-2}.

\bibitem{pv}
Palomar, D.~P. and Verd\'u, S. (2006).
Gradient of mutual information in linear vector Gaussian channels.
\emph{IEEE Trans. Inform. Theory} \textbf{52} 141--154.
\href{https://doi.org/10.1109/TIT.2005.860424}{doi:10.1109/\allowbreak TIT.2005.860424}.

\bibitem{pp}
Payar\'o, M. and Palomar, D.~P. (2009).
Hessian and concavity of mutual information, differential entropy, and entropy power in linear vector Gaussian channels.
\emph{IEEE Trans. Inform. Theory} \textbf{55} 3613--3628.
\href{https://doi.org/10.1109/TIT.2009.2023749}{doi:10.1109/\allowbreak TIT.2009.2023749}.
\arx{0903.1945}.

\bibitem{shannon}
Shannon, C.~E. (1959).
Coding theorems for a discrete source with a fidelity criterion.
\emph{IRE International Convention Record} \textbf{7}, part~4, 142--163.

\bibitem{st}
Song, A. and Talagrand, M. (2026).
A very short proof of the subgaussian convex-order comparison theorem.
Preprint, \arx{2610.07876}.

\bibitem{tal87}
Talagrand, M. (1987).
Regularity of Gaussian processes.
\emph{Acta Math.} \textbf{159} 99--149.
\href{https://doi.org/10.1007/BF02392556}{doi:10.1007/BF02392556}.

\bibitem{vh}
van Handel, R. (2025).
On the subgaussian comparison theorem.
\emph{Geometric Aspects of Functional Analysis}, to appear.
\arx{2512.18588v2}.

\bibitem{wv}
Wu, Y. and Verd\'u, S. (2012).
Functional properties of minimum mean-square error and mutual information.
\emph{IEEE Trans. Inform. Theory} \textbf{58} 1289--1301.
\href{https://doi.org/10.1109/TIT.2011.2174959}{doi:10.1109/\allowbreak TIT.2011.2174959}.

\bibitem{zadik}
Zadik, I. (2026).
A Bayesian proof and interpretation of Talagrand's majorizing measure theorem.
Preprint, \arx{2605.30321v3}.

\bibitem{zhang}
Zhang, Y. (2026).
Sharp one-dimensional sub-Gaussian comparison in convex order.
Preprint, \arx{2604.26819v2}.

\end{thebibliography}
\end{document}